\documentclass[a4paper,11pt]{amsart}
\usepackage[T1]{fontenc}
\usepackage{amssymb}
\usepackage[shortlabels]{enumitem}
\usepackage[colorlinks=true,linkcolor=blue,citecolor=blue,urlcolor=blue]{hyperref}
\usepackage{tikz}
\usetikzlibrary{arrows.meta,decorations.pathreplacing}
\usepackage{booktabs}

\theoremstyle{plain}
\newtheorem{main}{Theorem}

\newtheorem{theorem}{Theorem}[section]
\newtheorem{lemma}[theorem]{Lemma}
\newtheorem{proposition}[theorem]{Proposition}
\newtheorem{corollary}[theorem]{Corollary}
\theoremstyle{definition}
\newtheorem{definition}[theorem]{Definition}
\newtheorem{example}{Example}
\newtheorem{question}{Question}
\theoremstyle{remark}
\newtheorem{remark}[theorem]{Remark}

\newcommand{\N}{\mathbb N}
\newcommand{\R}{\mathbb R}
\newcommand{\Q}{\mathbb Q}
\newcommand{\Z}{\mathbb Z}
\newcommand{\M}{\mathfrak M}
\newcommand{\Mgen}{\M_{\mathrm{gen}}}
\newcommand{\Mdis}{\M_{\mathrm{dis}}}
\newcommand{\Merg}{\M_{\mathrm{erg}}}
\newcommand{\SG}{\M_{\mathrm{sgen}}}
\newcommand{\eps}{\varepsilon}
\newcommand{\cl}[1]{\overline{#1}}
\newcommand{\Ind}{\mathbf 1}
\DeclareMathOperator{\supp}{supp}
\DeclareMathOperator{\interior}{int}
\DeclareMathOperator{\Orb}{Orb}
\DeclareMathOperator{\occ}{occ}
\DeclareMathOperator{\sw}{sw}

\begin{document}

\title[Generic points and the Borel hierarchy]{Generic points, generated measures, and the Borel hierarchy}

\author[M. J.~Pacifico]{Maria Jos\'e Pacifico}
\address{Instituto de Matem\'atica, Universidade Federal do Rio de Janeiro, Av.\ Athos da Silveira Ramos 149, Cidade Universit\'aria -- Ilha do Fund\~ao, Rio de Janeiro 21945-909, Brazil}
\email{pacifico@im.ufrj.br}

\author[D.~A.~Sanhueza]{Diego Alonso Sanhueza}
\address{Instituto de Matem\'atica, Universidade Federal do Rio de Janeiro, Av.\ Athos da Silveira Ramos 149, Cidade Universit\'aria -- Ilha do Fund\~ao, Rio de Janeiro 21945-909, Brazil}
\email{sanhueza.diego.a@ufrj.br}

\thanks{MJP and DS were partially supported by CAPES-Finance Code 001. MJP was partially supported by CNPq-Brazil No. 302755/2026-8, CNPq Projeto Universal No. 404943/2023-3, FAPERJ Grant CNE E-26/200.160/2026(314147). DS was partially supported by FAPERJ Grant E-26/200.038/2025 -- SEI-260003/001152/2025 and CAPES-PrInt 88887.840543/2023-00.}


\begin{abstract}
Let $(X,f)$ be a topological dynamical system on a compact metric space. A point is generic for an invariant measure $\mu$ if the empirical measures along its orbit converge to $\mu$; let $\Mgen(f)$ be the set of invariant measures that admit a generic point. We characterize these measures through finite orbit segments, which shows that $\Mgen(f)$ is analytic, and prove that it is an $F_\sigma$ set when the rates of convergence of the empirical measures are eventually bounded. 
This condition cannot be removed: we construct subshifts for which $\Mgen(f)$ is not Borel, or has arbitrarily large Borel rank.
We introduce strongly generated measures, show that they form a closed set whose members have dense sets of generic points, and deduce that $\Mgen(f)$ is compact whenever they are dense in it.
Finally, we prove an obstruction to pointwise genericity (every point being generic for some measure) that extends a theorem of Downarowicz and Weiss, and we give an example of a generated measure with no generated lifting through a factor map.
\end{abstract}

\maketitle
\tableofcontents
\section{Introduction}\label{sec:intro}

\noindent Think of $f$ as the law of evolution of a system and of $f^j(x)$ as the state at time $j$ of a system started at $x$. The empirical measure $A_n(x)$ records which fraction of the first $n$ states falls in each region of $X$. A \emph{generic point} is an initial condition for which these fractions converge, region by region, to a limit; the limit is then an invariant probability measure $\mu$ that describes the long-run statistics of the orbit. Birkhoff's ergodic theorem says that almost every initial condition has this property when $\mu$ is ergodic, but it says nothing about non-ergodic measures. Whether a non-ergodic measure is the long-run statistics of a single orbit is a topological question about the system. In this paper we study the collection of invariant measures for which the answer is yes.

A \emph{topological dynamical system} (TDS) is a pair $(X,f)$, where $X$ is a compact metric space and $f\colon X\to X$ is continuous. For $x\in X$ and $n\ge1$ let
\[
A_n(x)=\frac1n\sum_{j=0}^{n-1}\delta_{f^j(x)}
\]
be the $n$-th empirical measure. A point $x$ is \emph{generic} for an $f$-invariant probability measure $\mu$ if $A_n(x)\to\mu$ in the weak$^*$ topology, that is, if $\frac1n\sum_{j<n}\varphi(f^jx)\to\int\varphi\,d\mu$ for every continuous $\varphi\colon X\to\R$. We denote by $G_\mu(f)$ the set of generic points of $\mu$. By Birkhoff's ergodic theorem, $\mu(G_\mu(f))=1$ if $\mu$ is ergodic. If $\mu$ is not ergodic, then $\mu(G_\mu(f))=0$ by the ergodic decomposition, and $G_\mu(f)$ may be empty. Hence the existence of generic points for non-ergodic measures is a topological question, which cannot be settled by measure-theoretic arguments alone:
\begin{center}
\emph{Which invariant measures admit generic points?}
\end{center}

Every invariant measure admits generic points under the specification property \cite{Sig74} and under several weaker specification-like or shadowing-like conditions; see \cite{CKLP22,Dat81,GK18,KLO17,PS07,ZZ20} for results and further references. The sets $G_\mu(f)$ also lie at the heart of multifractal analysis \cite{Bow73,PS07}. Their descriptive complexity has been studied as well: $G_\mu(f)$ is always a $\Pi^0_3$ set, and it is $\Pi^0_3$-complete for subshifts with a weak form of specification and at least two invariant measures \cite{AJKM20}.

In this paper we change the point of view. Instead of sets of generic points in $X$, we study the set
\[
\Mgen(f)=\{\mu\in\M(f):\ G_\mu(f)\ne\emptyset\}
\]
of invariant measures admitting generic points, as a subset of the space $\M(f)$ of invariant measures. We say that the measures in $\Mgen(f)$ are \emph{generated}, following Sigmund \cite{Sig71}. Here ``generated'' always means ``admits a generic point''. In the literature on subshifts and interval exchange transformations such measures are called \emph{generic measures} (see, for instance, \cite{CK19}); we avoid this term to prevent confusion with generic points and with generic properties in the sense of Baire category. A weaker notion is the following: an invariant measure $\mu$ is a \emph{distribution measure} if it is an accumulation point of $(A_n(x))_{n\ge1}$ for some $x\in X$. We denote by $\Mdis(f)$ the set of distribution measures. Clearly
\[
\Merg(f)\subseteq\Mgen(f)\subseteq\Mdis(f)\subseteq\M(f).
\]
The set $\M(f)$ is compact and $\Merg(f)$ is a $G_\delta$ subset of $\M(f)$. A standard argument shows that $\Mgen(f)$ and $\Mdis(f)$ are analytic (Proposition~\ref{prop:analytic}). It is natural to ask whether they are Borel. For $\Mgen(f)$ the answer is negative (Theorem~\ref{thm:E} below). For $\Mdis(f)$ it remains open.

\begin{question}\label{q:dis}
Is $\Mdis(f)$ a Borel subset of $\M(f)$ for every topological dynamical system $(X,f)$?
\end{question}

\subsection*{Generated measures and finite orbit segments}
To describe $\Mgen(f)$ we introduce a notion that detects, through finite orbit segments, whether a measure can be approximated by empirical measures of points of a given set. Let $d$ be a metric on $\M(X)$ inducing the weak$^*$ topology (fixed in Section~\ref{sec:prelim}).

\begin{definition}\label{def:genfromY}
Let $Y\subseteq X$ be nonempty. A measure $\mu\in\M(X)$ is \emph{generated from} $Y$ if there exist a sequence $(y_j)_{j\ge1}$ in $Y$, an increasing sequence $(N_j)_{j\ge1}$ of positive integers and a non-increasing sequence $(\alpha_j)_{j\ge1}$ of positive numbers converging to $0$ such that, for every $j\ge1$,
\begin{equation}\label{eq:A1}
d(A_m(y_j),\mu)<\alpha_i\qquad\text{whenever } N_i\le m<N_{i+1},\quad i=1,\dots,j.
\end{equation}
\end{definition}

A point is \emph{quasi-regular} if it is generic for some invariant measure; $Q(f)$ denotes the set of quasi-regular points.

\begin{main}\label{thm:A}
Let $(X,f)$ be a TDS and $\mu\in\M(f)$. The following are equivalent:
\begin{enumerate}[(i)]
\item $\mu$ is generated, that is, $\mu\in\Mgen(f)$.
\item $\mu$ is generated from some subset of $X$.
\item $\mu$ is generated from some subset of $Q(f)$.
\item $\mu$ is generated from every dense subset of $Q(f)$.
\item $\mu$ is generated from every dense subset of $X$.
\item $\mu$ is generated from every dense subset of $X$, for every non-increasing sequence $(\alpha_j)_{j\ge1}$ of positive numbers converging to $0$.
\end{enumerate}
\end{main}

In words: $\mu$ is generated if and only if, whatever dense set of initial conditions we are allowed to use, we can find initial conditions whose empirical measures follow $\mu$ on longer and longer ranges of scales; no limit has to be taken in $X$ to state the condition. Theorem~\ref{thm:A} is a criterion valid for every TDS. It uses only finite orbit segments and does not require the construction of a generic point. It also describes $\Mgen(f)$ as the set of measures for which a certain tree, whose nodes encode finite orbit data, has an infinite branch (Remark~\ref{rem:tree}). This description involves an existential quantifier over the uncountable set $\N^{\N}$ of possible rates of convergence, which is the source of the difficulty in deciding whether $\Mgen(f)$ is Borel. Controlling the rates by a single function removes this difficulty.

\begin{definition}\label{def:rates}
We say that $(X,f)$ has \emph{eventually bounded generic rates} if there is a function $g\colon\N\to\N$ such that every $\mu\in\Mgen(f)$ admits a point $x\in G_\mu(f)$ and an integer $j_0\ge1$ with
\[
d(A_m(x),\mu)\le\frac1j\qquad\text{for all } j\ge j_0\text{ and all } m\ge g(j).
\]
\end{definition}

Replacing $1/j$ by any sequence of positive numbers decreasing to $0$ gives an equivalent notion, by a reindexing of $g$.

\begin{main}\label{thm:B}
If $(X,f)$ has eventually bounded generic rates, then $\Mgen(f)$ is an $F_\sigma$ set. In particular, $\Mgen(f)$ is Borel.
\end{main}

Theorem~\ref{thm:E} below shows that the hypothesis of Theorem~\ref{thm:B} cannot be dropped.

\subsection*{Strongly generated measures}
A related question, of topological rather than descriptive nature, was posed by Gelfert and Kwietniak \cite{GK18}\footnote{The question is stated in the arXiv version, arXiv:1404.0456.}

\begin{question}[Gelfert--Kwietniak]\label{q:GK}
Let $(X,f)$ be a TDS such that $\Merg(f)$ is dense in $\M(f)$. Does every invariant measure admit generic points?
\end{question}

From our point of view, this question asks for conditions on a family $\mathcal D\subseteq\Mgen(f)$ ensuring that $\cl{\mathcal D}\subseteq\Mgen(f)$: if such a family is dense in $\M(f)$, then every invariant measure is generated. We give one such condition. Let $\rho$ denote the metric of $X$.

\begin{definition}\label{def:SG}
A measure $\nu\in\M(f)$ is \emph{strongly generated} if for all $\eps>0$ and $\delta>0$ there is $L=L(\nu,\eps,\delta)\in\N$ such that for every $x\in X$ and every $T\in\N$ there exist $z\in X$ and $s\in\{0,\dots,L\}$ with
\begin{itemize}
\item[(S1)] $\rho(f^kz,f^kx)<\delta$ for $0\le k<T$, and
\item[(S2)] $d\big(A_m(f^{T+s}z),\nu\big)<\eps$ for every $m\ge L$.
\end{itemize}
We denote by $\SG(f)$ the set of strongly generated measures.
\end{definition}

In words: whatever finite piece of orbit we have already followed (the orbit of $x$ up to time $T$), we can continue it, after a delay of at most $L$ steps, by an orbit that behaves like $\nu$ at all scales larger than $L$. The constant $L$ does not depend on $x$ or $T$.

\begin{main}\label{thm:C}
Let $(X,f)$ be a TDS. Then
\begin{enumerate}[(i)]
\item $\SG(f)$ is a closed subset of $\M(f)$;
\item every $\nu\in\SG(f)$ is generated, and $G_\nu(f)$ is dense in $X$.
\end{enumerate}
In particular, every measure in the closure of a family of strongly generated measures admits generic points.
\end{main}

\begin{corollary}\label{cor:C1}
If $\SG(f)$ is dense in $\Mgen(f)$, then $\Mgen(f)=\SG(f)$; in particular, $\Mgen(f)$ is compact.
\end{corollary}

\begin{corollary}\label{cor:C2}
If $\SG(f)$ is dense in $\M(f)$, then every invariant measure is strongly generated; in particular, every invariant measure admits generic points, and these are dense in $X$.
\end{corollary}

Under the specification property every generated measure is strongly generated and the ergodic measures are dense in $\M(f)$ \cite{Sig74}; thus Corollary~\ref{cor:C2} recovers the second part of Sigmund's theorem (Remark~\ref{rem:spec}). Ergodic measures need not be strongly generated, so Corollary~\ref{cor:C2} does not answer Question~\ref{q:GK} (Remark~\ref{rem:SG}).

\subsection*{Pointwise generic systems}
We say that $(X,f)$ is \emph{pointwise generic} if every point of $X$ is generic for some invariant measure, and \emph{pointwise ergodic} if every point is generic for some ergodic measure; the latter notion is due to Downarowicz and Weiss \cite{DW20}. These systems impose strong restrictions on how the sets of generic points of different measures can overlap.

\begin{main}\label{thm:D}
Let $(X,f)$ be a TDS and let $\mu_1\ne\mu_2$ be generated measures such that
\[
W=\interior\big(\cl{G_{\mu_1}(f)}\cap\cl{G_{\mu_2}(f)}\big)\ne\emptyset .
\]
Then there are $\varphi\in C(X)$ and a residual subset $B$ of $W$ such that $\limsup_nA_n\varphi(x)\ge1$ and $\liminf_nA_n\varphi(x)\le0$ for every $x\in B$. In particular, $(A_n(x))_{n\ge1}$ does not converge for $x\in B$, and $(X,f)$ is not pointwise generic. The hypothesis on $W$ holds if $G_{\mu_i}(f)\cap\supp\mu_i\ne\emptyset$ for $i=1,2$ and $\interior(\supp\mu_1\cap\supp\mu_2)\ne\emptyset$.
\end{main}

If $\mu_1,\mu_2$ are ergodic with full support, then $\cl{G_{\mu_i}(f)}=X$, so $W=X$ and Theorem~\ref{thm:D} is Theorem~1.1 of Downarowicz and Weiss \cite{DW24}: a dense $G_\delta$ set of points at which the averages of a fixed continuous function oscillate. Theorem~\ref{thm:D} localizes their result to the open set $W$ and replaces ergodicity and full support by the existence of generic points; the proof is theirs, adapted to this setting. For transitive and minimal systems it yields strong rigidity (Section~\ref{sec:pointwise}).

\subsection*{Generated measures need not be Borel}
Let $\sigma$ be the shift on $\{0,1\}^{\N_0}$, $p=0^\infty$, $q=1^\infty$ and $\mu_s=s\delta_p+(1-s)\delta_q$ for $s\in[0,1]$.

\begin{main}\label{thm:E}
For every analytic set $A\subseteq[\frac14,\frac12]$ there is a subshift $(X,\sigma)$ such that
\[
\M(\sigma)=\{\mu_s:\ s\in[0,1]\}\qquad\text{and}\qquad \Mgen(\sigma)=\{\delta_p,\delta_q\}\cup\{\mu_s:\ s\in A\}.
\]
In particular, $\Mgen(\sigma)$ is Borel if and only if $A$ is Borel; hence there are subshifts for which $\Mgen(\sigma)$ is not Borel, and subshifts for which $\Mgen(\sigma)$ has arbitrarily large Borel rank.
\end{main}

Taking for $A$ a suitable $G_\delta$ set we also obtain a system for which $\Mgen(f)$ is $G_\delta$ but not $F_\sigma$ (Corollary~\ref{cor:Gdelta}); by Theorem~\ref{thm:B} such a system does not have eventually bounded generic rates. The examples of Section~\ref{sec:examples} show that $\Mgen(f)$ may also be closed, a non-closed set that is both $G_\delta$ and $F_\sigma$, or a countable dense proper subset of $\M(f)$.

\medskip
\noindent\emph{Organization of the paper.} Section~\ref{sec:prelim} recalls the background (invariant measures and the weak$^*$ topology, Baire category, analytic sets) and fixes notation; each fact comes with a reference or a short proof. Section~\ref{sec:generic} collects basic facts on generic points and on the symbolic examples used throughout. Section~\ref{sec:generated} studies $\Mgen(f)$ and $\Mdis(f)$, proves Theorem~\ref{thm:A}, and treats factor maps. Theorems~\ref{thm:B}, \ref{thm:C}, \ref{thm:D} and \ref{thm:E} are proved in Sections~\ref{sec:B}, \ref{sec:C}, \ref{sec:pointwise} and \ref{sec:E}, respectively; after Section~\ref{sec:generated} these four sections are independent of each other, and each starts with a description of the idea of the proof. Section~\ref{sec:examples} contains examples, the final comments summarize what remains open, and a table of notation closes the paper.

\section*{AI Declaration}
The problems studied here, the overall strategy, and the main results were developed by the authors. 
During the preparation of the manuscript, the authors used Claude (Anthropic) for language editing, to explore alternative formulations of some statements, and to check bibliographic references. Some suggestions were incorporated into the simplification of proofs and the reformulation of Theorem E, which was initially presented as an example. The authors  take full responsibility for the content of the paper. No other software tools were used beyond standard typesetting software.
\section{Background and notation}\label{sec:prelim}

This section collects the standard facts used in the paper, with a reference or a short proof for each. A reader familiar with ergodic theory and descriptive set theory can go directly to Section~\ref{sec:generic}. General references are \cite{AH,KH,Phe,Par} for dynamics and measures, and \cite{Kec,Kur} for descriptive set theory.

\subsection{Topological dynamics}
Throughout, $(X,f)$ is a TDS, $\rho$ is the metric of $X$, and $C(X)$ is the space of continuous functions $X\to\R$ with the supremum norm $\|\cdot\|$. 
A {\em clopen} set is an open and closed subset of $X.$
We write $\Orb(x)=\{f^n(x):n\ge0\}$ for the forward orbit and $\omega(x)$ for the $\omega$-limit set of $x$, that is, the set of accumulation points of $(f^n(x))_n$; it is nonempty, closed, and $f(\omega(x))=\omega(x)$. A point $x$ is \emph{recurrent} if $x\in\omega(x)$, \emph{periodic} if $f^\ell(x)=x$ for some $\ell\ge1$, and \emph{pre-periodic} if $f^k(x)$ is periodic for some $k\ge0$. A point $x$ is \emph{non-wandering} if for every neighborhood $U$ of $x$ there is $n\ge1$ with $f^n(U)\cap U\ne\emptyset$; $\Omega(f)$ denotes the set of non-wandering points. A point is \emph{transitive} if its forward orbit is dense in $X$; $Tr(f)$ denotes the set of transitive points. The system is \emph{minimal} if $X$ has no proper nonempty closed set $B$ with $f(B)\subseteq B$; equivalently, every forward orbit is dense. A \emph{factor map} $\pi\colon(X,f)\to(Y,g)$ is a continuous surjection with $\pi\circ f=g\circ\pi$; it is a \emph{conjugacy} if it is a homeomorphism.

\subsection{Invariant measures and the weak$^*$ topology}
$\M(X)$ is the set of Borel probability measures on $X$. A sequence $\mu_k$ converges to $\mu$ in the \emph{weak$^*$ topology} if $\int\varphi\,d\mu_k\to\int\varphi\,d\mu$ for every $\varphi\in C(X)$. By the Riesz representation theorem and the Banach--Alaoglu theorem, $\M(X)$ is compact and convex, and it is metrizable because $C(X)$ is separable \cite[Chapter~II]{Par}. We fix a sequence $(\varphi_k)_{k\ge1}$ dense in the closed unit ball of $C(X)$ and the metric
\[
d(\mu,\nu)=\sum_{k\ge1}2^{-k}\Big|\int\varphi_k\,d\mu-\int\varphi_k\,d\nu\Big|
\]
on $\M(X)$, which induces the weak$^*$ topology. Since $|\int\varphi_k\,d\mu-\int\varphi_k\,d\nu|\le2$, we have $d\le2$. If $t_1,\dots,t_r\ge0$ and $\sum_it_i=1$, then
\begin{equation}\label{eq:convex}
d\Big(\sum_it_i\nu_i,\mu\Big)\le\sum_it_i\,d(\nu_i,\mu),
\end{equation}
because $\big|\int\varphi_k\,d(\sum_it_i\nu_i)-\int\varphi_k\,d\mu\big|\le\sum_it_i\big|\int\varphi_k\,d\nu_i-\int\varphi_k\,d\mu\big|$ for each $k$; multiply by $2^{-k}$ and sum.

A measure $\mu\in\M(X)$ is \emph{$f$-invariant} if $\int\varphi\circ f\,d\mu=\int\varphi\,d\mu$ for every $\varphi\in C(X)$. The set $\M(f)$ of invariant measures is a closed convex subset of $\M(X)$, hence compact. For $\mu\in\M(f)$ we have $f(\supp\mu)\subseteq\supp\mu$. The system is \emph{uniquely ergodic} if $\M(f)$ is a singleton.

\subsection{Empirical measures}
For $x\in X$ and $n\ge1$, the empirical measure $A_n(x)=\frac1n\sum_{j<n}\delta_{f^j(x)}$ is a probability measure on $X$, and $A_n\colon X\to\M(X)$ is continuous because $x\mapsto\delta_x$ is continuous. Two elementary facts will be used constantly. First, for $a,b\ge1$,
\begin{equation}\label{eq:split}
A_{a+b}(x)=\frac a{a+b}A_a(x)+\frac b{a+b}A_b(f^ax),
\end{equation}
since the first $a+b$ points of the orbit of $x$ are the first $a$ points followed by the first $b$ points of the orbit of $f^a(x)$. Second, every accumulation point of $(A_n(x))_n$ is $f$-invariant: for $\varphi\in C(X)$,
\[
\Big|\int\varphi\circ f\,dA_n(x)-\int\varphi\,dA_n(x)\Big|=\frac1n\big|\varphi(f^nx)-\varphi(x)\big|\le\frac{2\|\varphi\|}n .
\]
In particular $\M(f)\ne\emptyset$.

\subsection{Ergodic measures}
An invariant measure $\mu$ is \emph{ergodic} if every Borel set $B$ with $f^{-1}(B)=B$ has $\mu(B)\in\{0,1\}$. Equivalently, $\mu$ is an extreme point of $\M(f)$; the set $\Merg(f)$ of ergodic measures is a $G_\delta$ subset of $\M(f)$ \cite{Phe,Par}. We use two classical theorems.

\emph{Birkhoff's ergodic theorem.} If $\mu$ is ergodic and $\varphi\in L^1(\mu)$, then $\frac1n\sum_{j<n}\varphi(f^jx)\to\int\varphi\,d\mu$ for $\mu$-almost every $x$.

\emph{Ergodic decomposition.} Every $\mu\in\M(f)$ is a barycenter $\mu=\int\nu\,d\tau(\nu)$ of a Borel probability measure $\tau$ on $\Merg(f)$.

Applying Birkhoff's theorem to a countable dense subset of $C(X)$ gives $\mu(G_\mu(f))=1$ for ergodic $\mu$, where $G_\mu(f)$ is the set of generic points of $\mu$ (Definition in Section~\ref{sec:generic}). Together with the ergodic decomposition, it gives $\mu(Q(f))=1$ for every $\mu\in\M(f)$, where $Q(f)$ is the set of points that are generic for some invariant measure. It also gives $\mu(G_\mu(f))=0$ if $\mu$ is not ergodic: the sets $G_\nu(f)$, $\nu\in\M(f)$, are pairwise disjoint, so $\nu(G_\mu(f))=0$ for every ergodic $\nu\ne\mu$, and $\tau(\{\mu\})=0$ because $\mu\notin\Merg(f)$; hence $\mu(G_\mu(f))=\int\nu(G_\mu(f))\,d\tau(\nu)=0$.

We also use \emph{Poincar\'e's recurrence theorem}: for $\mu\in\M(f)$, $\mu$-almost every point is recurrent.

\subsection{Baire category}
A subset of a topological space is \emph{residual} if it contains a countable intersection of dense open sets. By the Baire category theorem, in a complete metric space, and in particular in a compact metric space or an open subset of one, residual sets are dense; in particular a countable union of closed sets with empty interior has empty interior. A set is $G_\delta$ if it is a countable intersection of open sets, and $F_\sigma$ if it is a countable union of closed sets.

\subsection{Borel and analytic sets}
A \emph{Polish space} is a separable completely metrizable space; examples are compact metric spaces, $\R$, the Cantor space $C=\{0,1\}^{\N}$ and the Baire space $\N^{\N}$. We use the Borel classes $\Sigma^0_\alpha$ and $\Pi^0_\alpha$ as in \cite{Kec,Kur}: $\Sigma^0_1$ are the open sets, $\Pi^0_1$ the closed sets, $\Sigma^0_2=F_\sigma$, $\Pi^0_2=G_\delta$, and $\Pi^0_3=F_{\sigma\delta}$. Following \cite[Section~22.B]{Kec}, a set $B\subseteq X$ is $\Pi^0_\alpha$-complete if $B\in\Pi^0_\alpha(X)$ and every $\Pi^0_\alpha$ subset of a zero-dimensional Polish space is a continuous preimage of $B$; such a set is not $\Sigma^0_\alpha$.

A subset of a Polish space is \emph{analytic} if it is the projection of a Borel subset of a product of Polish spaces. The facts that we use are the following (see \cite[Sections~3, 14, 22 and 24]{Kec}).
\begin{enumerate}[(F1)]
\item Borel sets are analytic; countable unions and intersections of analytic sets are analytic; images and preimages of analytic sets under continuous maps are analytic.
\item A nonempty set is analytic if and only if it is the image of $\N^{\N}$ under a continuous map.
\item $\N^{\N}$ is homeomorphic to the $G_\delta$ subset of $C$ formed by the sequences with infinitely many ones.
\item Every uncountable Polish space contains an analytic set that is not Borel, and Borel sets of arbitrarily large rank.
\item If $F\colon X\to Y$ is a pointwise limit of continuous maps (a map of \emph{Baire class~1}) with $X$ Polish and $Y$ separable metric, then $F^{-1}(\text{closed})$ is $G_\delta$ and the set of continuity points of $F$ is a dense $G_\delta$.
\end{enumerate}
Analytic sets need not be Borel, which is the source of the phenomena described in Theorem~\ref{thm:E}.

\subsection{Symbolic dynamics}
Let $\Sigma_2=\{0,1\}^{\N_0}$ with the metric $\rho(x,y)=2^{-\min\{l:x_l\ne y_l\}}$ and the shift $(\sigma x)_l=x_{l+1}$. A \emph{subshift} is a nonempty closed $\sigma$-invariant subset of $\Sigma_2$ \cite{LM,Bru}. For a word $w$ of length $L$ let $[w]$ be the corresponding cylinder, which is clopen, and
\[
\occ_n(x,w)=\#\{0\le l<n:\ x_l\cdots x_{l+L-1}=w\},
\]
so that $A_n(x)([w])=\occ_n(x,w)/n$.
We say that $x$ has a \emph{switch} at $l$ if $x_l\ne x_{l+1}$. Let $p=0^\infty$, $q=1^\infty$, and
\[
\mu_s=s\,\delta_p+(1-s)\,\delta_q\quad(s\in[0,1]),\qquad Z=\{p,q\}\cup\{0^a1^\infty,\ 1^a0^\infty:\ a\ge1\},
\]
so $Z$ is the set of sequences with at most one switch. It is closed and $\sigma$-invariant, and $s\mapsto\mu_s$ is a homeomorphism of $[0,1]$ onto the set of probability measures on $\{p,q\}$.

\section{Generic points}\label{sec:generic}

\begin{definition}
A point $x\in X$ is \emph{generic} for $\mu\in\M(f)$ if $A_n(x)\to\mu$ in the weak$^*$ topology; $G_\mu(f)$ is the set of such points. Thus $Q(f)=\bigcup_{\mu\in\M(f)}G_\mu(f)$, and the sets $G_\mu(f)$ are pairwise disjoint.
\end{definition}

The following is a direct application of the Portmanteau theorem \cite[Theorem~6.1]{Par}.

\begin{proposition}\label{prop:portmanteau}
For $x\in X$ and $\mu\in\M(f)$ the following are equivalent:
\begin{enumerate}[(i)]
\item $x\in G_\mu(f)$;
\item $\limsup_n\frac1n\#\{0\le j<n:f^jx\in C\}\le\mu(C)$ for every closed set $C\subseteq X$;
\item $\liminf_n\frac1n\#\{0\le j<n:f^jx\in U\}\ge\mu(U)$ for every open set $U\subseteq X$;
\item $\lim_n\frac1n\#\{0\le j<n:f^jx\in B\}=\mu(B)$ for every Borel set $B$ with $\mu(\partial B)=0$.
\end{enumerate}
\end{proposition}

\begin{lemma}\label{lem:omega}
Let $\mu\in\M(f)$.
\begin{enumerate}[(a)]
\item $f^{-1}(G_\mu(f))=G_\mu(f)$; in particular $f(G_\mu(f))\subseteq G_\mu(f)$.
\item If $x\in G_\mu(f)$, then $\supp\mu\subseteq\omega(x)$. If moreover $x$ is pre-periodic or $x\in\supp\mu$, then $\omega(x)=\supp\mu$.
\item If $y\in G_\mu(f)\cap\supp\mu$, then $y$ is recurrent and $\supp\mu\subseteq\cl{G_\mu(f)}$.
\end{enumerate}
\end{lemma}

\begin{proof}
(a) By \eqref{eq:split}, $A_{n+1}(x)=\frac1{n+1}\delta_x+\frac n{n+1}A_n(fx)$, so $A_n(x)\to\mu$ if and only if $A_n(fx)\to\mu$.

(b) Let $x\in G_\mu(f)$. If $x$ is pre-periodic, then $\omega(x)$ is a periodic orbit $O$, and $A_n(x)$ converges to the uniform measure on $O$; hence $\mu$ is that measure and $\supp\mu=O=\omega(x)$. Suppose now that $x$ is not pre-periodic, so the points $f^jx$ are pairwise distinct. By invariance, $\mu(\{f^{j+1}x\})=\mu(f^{-1}\{f^{j+1}x\})\ge\mu(\{f^jx\})$, so $j\mapsto\mu(\{f^jx\})$ is non-decreasing; since the total mass is at most $1$ and the points are distinct, it vanishes. Thus $\mu(\Orb(x))=0$. By Proposition~\ref{prop:portmanteau}(ii) with $C=\cl{\Orb(x)}=\Orb(x)\cup\omega(x)$ we get $\mu(C)=1$, hence $\mu(\omega(x))=1$ and $\supp\mu\subseteq\omega(x)$. If $x\in\supp\mu$, then $\Orb(x)\subseteq\supp\mu$, because $\supp\mu$ is closed and forward invariant, so $\omega(x)\subseteq\supp\mu$.

(c) By (b), $\omega(y)=\supp\mu\ni y$, so $y$ is recurrent. By (a), $\Orb(y)\subseteq G_\mu(f)$, hence $\supp\mu=\omega(y)\subseteq\cl{\Orb(y)}\subseteq\cl{G_\mu(f)}$.
\end{proof}

\begin{proposition}\label{prop:finite-omega}
If $\omega(x)$ is finite, then $\omega(x)=\Orb(p)$ for a periodic point $p$ of period $r$, and $x\in G_{\mu_p}(f)$ with $\mu_p=\frac1r\sum_{k<r}\delta_{f^kp}$.
\end{proposition}

\begin{proof}
Since $f(\omega(x))=\omega(x)$ and $\omega(x)$ is finite, $f$ permutes $\omega(x)$, so every point of $\omega(x)$ is periodic. If $\omega(x)$ is a single point, then $f^nx\to p$ and the claim is clear. Otherwise let $3\kappa=\min\{\rho(a,b):a\ne b\in\omega(x)\}$. Choose $0<\eta<\kappa$ with $\rho(f(y),f(z))<\kappa$ whenever $z\in\omega(x)$ and $\rho(y,z)<\eta$. There is $n_0$ such that for $n\ge n_0$ the point $f^nx$ lies within $\eta$ of a unique $z_n\in\omega(x)$. Then $\rho(f^{n+1}x,f(z_n))<\kappa$ and $\rho(f^{n+1}x,z_{n+1})<\kappa$, and both $f(z_n),z_{n+1}\in\omega(x)$; since the distance between distinct points of $\omega(x)$ is at least $3\kappa>2\kappa$, we get $z_{n+1}=f(z_n)$. Hence $z_n=f^{n-n_0}(z_{n_0})$ for $n\ge n_0$, and $\omega(x)=\Orb(z_{n_0})$. Applying the same argument with $\eta$ arbitrarily small (the points $z_n$ are uniquely determined) gives $\rho(f^nx,f^{n-n_0}p)\to0$ for $p=z_{n_0}$. Hence the Birkhoff averages of every $\varphi\in C(X)$ along $x$ and along $p$ have the same limit, which is $\int\varphi\,d\mu_p$.
\end{proof}

\begin{proposition}\label{prop:Pi03}
For every $\mu\in\M(f)$, the set $G_\mu(f)$ belongs to $\Pi^0_3$.
\end{proposition}

\begin{proof}
Since each $A_n$ is continuous,
$G_\mu(f)=\bigcap_{k\ge1}\bigcup_{N\ge1}\bigcap_{n\ge N}\{x:\ d(A_n(x),\mu)\le1/k\}$ is a countable intersection of $F_\sigma$ sets.
\end{proof}

This bound cannot be improved in general: $G_\mu(f)$ is $\Pi^0_3$-complete for subshifts with a weak form of specification and at least two invariant measures \cite{AJKM20}. (For a one-point system, $G_\mu(f)=X$ is clopen.)

\subsection{Generic points in $\Sigma_2$}
Since linear combinations of indicator functions of cylinders are dense in $C(\Sigma_2)$ and cylinders are clopen, $x$ is generic for $\mu$ if and only if $\occ_n(x,w)/n\to\mu([w])$ for every word $w$. For the measures $\mu_s$ this reduces to two conditions.

\begin{proposition}\label{prop:criterion}
Let $x\in\Sigma_2$ and $s\in[0,1]$. Then $x$ is generic for $\mu_s$ if and only if
\[
\text{(a)}\ \ \frac{\occ_n(x,01)}n\to0\qquad\text{and}\qquad\text{(b)}\ \ \frac{\occ_n(x,0)}n\to s.
\]
In this case $\sigma^m(x)$ is generic for $\mu_s$ for every $m\ge0$.
\end{proposition}

\begin{proof}
If $x$ is generic for $\mu_s$, then (a) and (b) hold because $\mu_s([01])=0$ and $\mu_s([0])=s$. Conversely, assume (a) and (b), and let $\sw_n(x)$ be the number of switches of $x$ at positions $l<n$. Switches alternate between occurrences of $01$ and of $10$, so $\sw_n(x)\le2\occ_n(x,01)+1$; hence $\sw_{n+L}(x)/n\to0$ for each fixed $L$. Let $w$ be a word of length $L$. If $w$ is not constant, every occurrence of $w$ at a position $l<n$ contains a switch at a position in $[l,l+L-2]$, so $\occ_n(x,w)\le L\,\sw_{n+L}(x)$. If $w=0^L$, a position $l<n$ with $x_l=0$ that does not start an occurrence of $w$ has a switch in $[l,l+L-2]$, so $|\occ_n(x,0^L)-\occ_n(x,0)|\le L\,\sw_{n+L}(x)$; the case $w=1^L$ is analogous, using $\occ_n(x,1)=n-\occ_n(x,0)$. Hence $\occ_n(x,w)/n\to\mu_s([w])$ for every word $w$, and $x$ is generic for $\mu_s$. Finally $|\occ_n(\sigma^mx,w)-\occ_n(x,w)|\le m$, so the same holds for $\sigma^m(x)$.
\end{proof}

We say that $x\in\Sigma_2$ is \emph{$r$-sparse} if any two consecutive switches of $x$ are at distance at least $r$ (the first run of $x$ is allowed to be shorter).

\begin{lemma}\label{lem:Z}
\begin{enumerate}[(a)]
\item Every point of $Z$ is generic for $\delta_p$ or $\delta_q$, and the only recurrent points of $Z$ are $p$ and $q$.
\item If $z^{(i)}\to z$ in $\Sigma_2$ and $z^{(i)}$ is $r_i$-sparse with $r_i\to\infty$, then $z\in Z$.
\item Let $X\subseteq\Sigma_2$ be a subshift containing $p$ and $q$ such that $\omega(x)\subseteq Z$ for every $x\in X\setminus Z$. Then $\M(\sigma|_X)=\{\mu_s:s\in[0,1]\}$.
\end{enumerate}
\end{lemma}

\begin{proof}
(a) is immediate. (b) Fix $L$ and $i$ so large that $z^{(i)}$ and $z$ agree on $[0,L]$ and $r_i>L$. Two switches of $z^{(i)}$ in $[0,L-1]$ would be at distance less than $L<r_i$, so $z$ has at most one switch in $[0,L-1]$. As $L$ is arbitrary, $z$ has at most one switch. (c) A point of $X\setminus Z$ is not recurrent, since $\omega(x)\subseteq Z$ and $x\notin Z$; points of $Z\setminus\{p,q\}$ are not recurrent either. By Poincar\'e's recurrence theorem every invariant measure is carried by $\{p,q\}$, that is, it equals some $\mu_s$; conversely every $\mu_s$ is invariant.
\end{proof}

\section{Generated measures}\label{sec:generated}

Recall that $\Mgen(f)$ is the set of invariant measures admitting a generic point, and $\Mdis(f)$ the set of distribution measures. We have
\[
\emptyset\ne\Merg(f)\subseteq\Mgen(f)\subseteq\Mdis(f)\subseteq\M(f).
\]

\begin{proposition}\label{prop:analytic}
The sets $\Mgen(f)$ and $\Mdis(f)$ are analytic subsets of $\M(f)$.
\end{proposition}

\begin{proof}
Since each $A_n$ is continuous, the sets
\[
\mathcal G=\bigcap_{k\ge1}\bigcup_{N\ge1}\bigcap_{n\ge N}\{(x,\mu)\in X\times\M(f):\ d(A_n(x),\mu)\le\tfrac1k\},
\]
\[
\mathcal D=\bigcap_{k\ge1}\bigcap_{N\ge1}\bigcup_{n\ge N}\{(x,\mu)\in X\times\M(f):\ d(A_n(x),\mu)<\tfrac1k\}
\]
are Borel subsets of the compact metric space $X\times\M(f)$. We have $(x,\mu)\in\mathcal G$ if and only if $x\in G_\mu(f)$, and $(x,\mu)\in\mathcal D$ if and only if $\mu$ is an accumulation point of $(A_n(x))_n$. Thus $\Mgen(f)$ and $\Mdis(f)$ are the projections of $\mathcal G$ and $\mathcal D$ onto $\M(f)$, and projections of Borel sets are analytic \cite[Section~14.A]{Kec}.
\end{proof}

\subsection{Proof of Theorem~\ref{thm:A}}\label{subsec:proofA}

\noindent\emph{Idea of the proof.} If $x$ is generic for $\mu$, then every point $y$ close enough to $x$ has $A_m(y)$ close to $A_m(x)$ for all $m$ up to any prescribed bound, because each $A_m$ is continuous; hence $y$ looks like $\mu$ at the scales $[N_i,N_{i+1})$ with $N_{i+1}$ as large as we wish. Conversely, if points $y_j$ look like $\mu$ at all scales up to $N_{j+1}$, then a limit point $x$ of $(y_j)$ looks like $\mu$ at all scales, that is, $x$ is generic. Only finite orbit segments of the points $y_j$ enter the hypothesis, and this is what makes the criterion useful for descriptive set theory.

If $Y=\{x\}$, then we may take $y_j=x$ for all $j$, and \eqref{eq:A1} says exactly that $d(A_m(x),\mu)<\alpha_i$ for $N_i\le m<N_{i+1}$ and all $i\ge1$; hence $\{x\}$ generates $\mu$ if and only if $x\in G_\mu(f)$ (given $x\in G_\mu(f)$ and any $(\alpha_j)$, choose $N_j$ increasing with $d(A_m(x),\mu)<\alpha_j$ for $m\ge N_j$).

\begin{proof}[Proof of Theorem~\ref{thm:A}]
\emph{(i)$\Rightarrow$(vi).} Let $x\in G_\mu(f)$, let $Y\subseteq X$ be dense and let $(\alpha_j)_{j\ge1}$ be non-increasing with $\alpha_j\to0$. There is an increasing sequence $(N_j)_{j\ge1}$ with $d(A_m(x),\mu)<\alpha_j/2$ for all $m\ge N_j$. Since $Y$ is dense and each $A_m$ is continuous, for every $j$ there is $y_j\in Y$ with $d(A_m(y_j),A_m(x))<\alpha_j/2$ for $m=1,\dots,N_{j+1}-1$. Let $1\le i\le j$ and $N_i\le m<N_{i+1}$. Then $d(A_m(x),\mu)<\alpha_i/2$ and $\alpha_j\le\alpha_i$, so
\[
d(A_m(y_j),\mu)\le d(A_m(y_j),A_m(x))+d(A_m(x),\mu)<\tfrac{\alpha_j}2+\tfrac{\alpha_i}2\le\alpha_i .
\]
Thus \eqref{eq:A1} holds, and $\mu$ is generated from $Y$ with the given sequence $(\alpha_j)$.

\smallskip
\emph{(i)$\Rightarrow$(iv).} The previous argument only uses that $Y$ contains points arbitrarily close to $x$. This holds when $Y$ is dense in $Q(f)$, because $x\in Q(f)$.

\smallskip
\emph{(vi)$\Rightarrow$(v)$\Rightarrow$(ii) and (iv)$\Rightarrow$(iii)$\Rightarrow$(ii).} These are immediate: take $Y=X$ in (v), and $Y=Q(f)$ in (iv) (note $Q(f)\ne\emptyset$).

\smallskip
\emph{(ii)$\Rightarrow$(i).} Let $Y$ generate $\mu$ with sequences $(y_j)$, $(N_j)$, $(\alpha_j)$ as in Definition~\ref{def:genfromY}. By compactness there is a subsequence $y_{j_k}\to x\in X$. We claim $x\in G_\mu(f)$. Let $\eps>0$ and fix $j$ with $\alpha_j<\eps/2$. Let $n\ge N_j$ and let $i\ge j$ be such that $N_i\le n<N_{i+1}$. Since $A_n$ is continuous, we can choose $k$ with $j_k\ge i$ and $d(A_n(x),A_n(y_{j_k}))<\alpha_j$. By \eqref{eq:A1} applied to $y_{j_k}$, $d(A_n(y_{j_k}),\mu)<\alpha_i\le\alpha_j$. Hence
\[
d(A_n(x),\mu)<2\alpha_j<\eps\qquad\text{for all } n\ge N_j,
\]
that is, $A_n(x)\to\mu$.
\end{proof}

\begin{corollary}\label{cor:genfromY}
\begin{enumerate}[(a)]
\item $\mu$ is generated from $Y$ if and only if $\mu$ has a generic point in $\cl Y$.
\item If $Y$ is dense in $Q(f)$ and $(\alpha_j)$ is non-increasing with $\alpha_j\to0$, then every $\mu\in\Mgen(f)$ is generated from $Y$ with this sequence $(\alpha_j)$.
\end{enumerate}
\end{corollary}

\begin{proof}
(b) is the proof of (i)$\Rightarrow$(iv). In (a), the limit point $x$ constructed in (ii)$\Rightarrow$(i) lies in $\cl Y$; conversely, if $x\in G_\mu(f)\cap\cl Y$, the proof of (i)$\Rightarrow$(vi) applies with points $y_j\in Y$ close to $x$.
\end{proof}

\begin{remark}\label{rem:tree}
Fix a countable dense set $Y\subseteq Q(f)$ and $\alpha_j=1/j$. By Theorem~\ref{thm:A} and Corollary~\ref{cor:genfromY}(b), $\mu\in\Mgen(f)$ if and only if there is an increasing sequence $(N_j)$ such that, for every $j$, some $y\in Y$ satisfies $d(A_m(y),\mu)<1/i$ for $N_i\le m<N_{i+1}$, $i=1,\dots,j$. For a fixed $(N_j)$ this defines a $G_\delta$ subset of $\M(f)$ (finitely many strict inequalities for each $y$, a countable union over $y\in Y$, and a countable intersection over $j$). Hence $\Mgen(f)$ is the projection of a $G_\delta$ subset of $\M(f)\times\N^{\N}$, which gives another proof of Proposition~\ref{prop:analytic}. Equivalently, $\mu$ is generated if and only if the tree of finite sequences $(N_1<\dots<N_{j+1})$ satisfying the condition has an infinite branch. This tree is infinitely branching, so branches of arbitrarily large finite length do not give an infinite branch; this is the obstruction to replacing the quantifier over $\N^{\N}$ by quantifiers over $\N$, which would show that $\Mgen(f)$ is Borel. Theorem~\ref{thm:E} shows that this obstruction is real.
\end{remark}

\subsection{Factors and conjugacies}\label{subsec:factors}

Let $\pi\colon(X,f)\to(Y,g)$ be a factor map, that is, a continuous surjection with $\pi\circ f=g\circ\pi$. Then $\pi_*\colon\M(f)\to\M(g)$ is continuous and onto, and $A_n(\pi x)=\pi_*A_n(x)$. Hence $\pi(G_\mu(f))\subseteq G_{\pi_*\mu}(g)$, and
\begin{equation}\label{eq:factor}
\pi_*(\Mgen(f))\subseteq\Mgen(g).
\end{equation}
If $h$ is a conjugacy, applying \eqref{eq:factor} to $h$ and $h^{-1}$ shows that $h_*$ is a homeomorphism of $\M(f)$ onto $\M(g)$ with $h_*(\Mgen(f))=\Mgen(g)$. Thus the Borel class of $\Mgen(f)$ is invariant under conjugacy.

For the reverse inclusion in \eqref{eq:factor} one faces a lifting problem. At the level of points it has been studied by Kamae \cite{Kam73,Kam76} and, more recently, by Downarowicz and Weiss \cite{DW24} (see also \cite{LQW03}). They show that if $X$ has the weak specification property, $\mu$ is an ergodic measure on $X$, $\xi$ is a joining of $\mu$ with a measure $\nu$ on $Y$, and $y$ is quasi-generic for $\nu$, then some $x$ generic for $\mu$ makes $(x,y)$ quasi-generic for $\xi$. Without such hypotheses generic points need not lift (Proposition~\ref{prop:nonlift}). At the level of measures the question reads: \emph{does every generated measure of $g$ admit a generated lifting?} For ergodic measures the answer is positive.

\begin{proposition}\label{prop:ergodic-lift}
Let $\pi\colon(X,f)\to(Y,g)$ be a factor map and $\nu\in\Merg(g)$. Then there is $\mu\in\Mgen(f)$ with $\pi_*\mu=\nu$.
\end{proposition}

\begin{proof}
Let $\lambda\in\M(f)$ with $\pi_*\lambda=\nu$. Since $\nu(G_\nu(g))=1$, the set $\pi^{-1}(G_\nu(g))$ has full $\lambda$-measure; the set $Q(f)$ also has full $\lambda$-measure. Take $x\in Q(f)\cap\pi^{-1}(G_\nu(g))$ and let $\mu$ be the measure generated by $x$. Then $\pi(x)$ is generic for $\pi_*\mu$ and for $\nu$, so $\pi_*\mu=\nu$.
\end{proof}

\begin{proposition}\label{prop:factors}
Let $\pi\colon(X,f)\to(Y,g)$ be a factor map.
\begin{enumerate}[(a)]
\item If $\Mgen(f)=\M(f)$, then $\Mgen(g)=\M(g)$.
\item If $(X,f)$ is pointwise ergodic, then so is $(Y,g)$; in particular $\Mgen(g)=\Merg(g)$.
\item If $\Mgen(f)$ is compact and either every $\nu\in\Mgen(g)$ has a generated lifting or $\Mgen(g)=\Merg(g)$, then $\Mgen(g)$ is compact.
\end{enumerate}
\end{proposition}

\begin{proof}
(a) Every $\nu\in\M(g)$ lifts to some $\mu\in\M(f)=\Mgen(f)$, and $\nu\in\Mgen(g)$ by \eqref{eq:factor}.
(b) Every $y\in Y$ is of the form $\pi(x)$ with $x$ generic for an ergodic $\mu$; then $y$ is generic for $\pi_*\mu$, which is ergodic.
(c) In both cases every $\nu\in\Mgen(g)$ has a generated lifting (in the second case by Proposition~\ref{prop:ergodic-lift}). With \eqref{eq:factor} this gives $\Mgen(g)=\pi_*(\Mgen(f))$, a continuous image of a compact set.
\end{proof}

For non-ergodic measures the answer to the lifting question is negative.

\begin{proposition}\label{prop:nonlift}
There are a factor map $\pi\colon(X,f)\to(Y,g)$ and $\nu\in\Mgen(g)$ such that no $\lambda\in\M(f)$ with $\pi_*\lambda=\nu$ is generated. In particular, the inclusion \eqref{eq:factor} can be strict.
\end{proposition}

\begin{proof}
Let $y=0^11^10^21^20^31^3\cdots\in\Sigma_2$, $Y=\cl{\Orb(y)}$, $g=\sigma|_Y$ and $\nu=\mu_{1/2}$. The $k$-th pair $0^k1^k$ occupies $[k(k-1),k(k+1))$, so the first $k$ pairs have total length $P_k=k(k+1)$. The set of switches of $y$ is $E=\{k^2-1,\ k(k+1)-1:\ k\ge1\}$, and consecutive elements of $E$ differ by $k$ or $k+1$. Let $M_r=2^{r^2}$ for $r\ge0$, and let $u^*\in\Sigma_2$ be given by $u^*_l=1$ if and only if $l\in[M_{2r},M_{2r+1})$ for some $r\ge0$. Let $X=Y\times\Sigma_2$, $\pi(z,u)=z$ and
\[
f(z,u)=\begin{cases}(\sigma z,\sigma u),& z_0=z_1,\\ (\sigma z,u^*),& z_0\ne z_1.\end{cases}
\]
The map $f$ is continuous, because the case distinction depends only on $z_0z_1$, and $\pi$ is a factor map.

\smallskip
\noindent\emph{Step 1: every $\sigma^m(y)$ is generic for $\nu$.} The word $01$ occurs in $y$ only at the positions $k^2-1$, so $\occ_n(y,01)\le\sqrt n+1$. Let $D(n)=\occ_n(y,0)-\occ_n(y,1)$. Each pair contributes $0$ to $D$, so $D(P_k)=0$, and $0\le D(n)\le k+1\le\sqrt n+1$ for $P_k\le n\le P_{k+1}$. Hence $\occ_n(y,0)/n=\frac12+\frac{D(n)}{2n}\to\frac12$, and Proposition~\ref{prop:criterion} applies.

\smallskip
\noindent\emph{Step 2: $G_\nu(g)=\{\sigma^m(y):m\ge0\}$.} Let $z=\lim_i\sigma^{m_i}(y)$ with $z\notin\Orb(y)$. Then $m_i\to\infty$, and since the gaps between consecutive elements of $E$ tend to infinity, $\sigma^{m_i}(y)$ is $r_i$-sparse with $r_i\to\infty$. By Lemma~\ref{lem:Z}(b), $z\in Z$, and by Lemma~\ref{lem:Z}(a) $z$ is generic for $\delta_p$ or $\delta_q$, not for $\nu$.

\smallskip
\noindent\emph{Step 3: for every $m\ge0$ and $u\in\Sigma_2$, the point $x=(\sigma^my,u)$ is not generic for any measure.} Let $\Psi(z,u)=\Ind_{\{z_0=0\}}u_0$, which is continuous. Write $f^h(x)=(\sigma^{m+h}y,u^{(h)})$; then $u^{(h+1)}=\sigma u^{(h)}$ if $m+h\notin E$ and $u^{(h+1)}=u^*$ if $m+h\in E$. Let $\tau=\min\{h:m+h\in E\}$ and, for $l\ge0$, let $\kappa(l)$ be the first position of the run of $y$ containing $l$. By induction, $u^{(h)}=\sigma^{m+h-\kappa(m+h)}u^*$ for $h>\tau$. Hence $\Psi(f^hx)=\psi(m+h)$ for $h>\tau$, where $\psi(l)=\Ind_{\{y_l=0\}}u^*_{l-\kappa(l)}$. A run $0^k$ contributes $\sum_{s<k}u^*_s$ to the sum of $\psi$, and a run $1^k$ contributes $0$, so
\[
\sum_{l<P_k}\psi(l)=\sum_{s<k}(k-s)\,u^*_s=:W_k .
\]
Since all terms lie in $\{0,1\}$, comparing the two sums term by term gives
\[
\Big|\sum_{h<P_k-m}\Psi(f^hx)-W_k\Big|\le m+\tau+1 .
\]
If $k=M_{2r+1}$, then $u^*=1$ on $[M_{2r},k)$, so $W_k\ge\frac12(k-M_{2r})(k-M_{2r}+1)$ and
\[
\frac{W_k}{P_k}\ge\frac12\Big(1-\frac{M_{2r}}k\Big)^2\ge\frac12-2^{-(4r+1)} .
\]
If $k=M_{2r+2}$, then $u^*=0$ on $[M_{2r+1},k)$, so $W_k\le kM_{2r+1}$ and $W_k/P_k\le M_{2r+1}/(k+1)\le2^{-(4r+3)}$. Since $m$ and $\tau$ are fixed and $P_k\to\infty$, the averages $\frac1n\sum_{h<n}\Psi(f^hx)$ with $n=P_k-m$ have $\liminf$ at least $\frac12$ along $k=M_{2r+1}$ and tend to $0$ along $k=M_{2r+2}$. Hence $(A_n(x))_n$ does not converge.

\smallskip
\noindent\emph{Step 4: conclusion.} Let $\lambda\in\M(f)$ with $\pi_*\lambda=\nu$, and suppose $x\in G_\lambda(f)$. Then $\pi(x)$ is generic for $\nu$, so by Step 2, $x=(\sigma^my,u)$ for some $m$ and $u$, contradicting Step 3. Hence no lifting of $\nu$ is generated.
\end{proof}

\section{Proof of Theorem~\ref{thm:B}}\label{sec:B}

The proof of Proposition~\ref{prop:analytic} writes $\Mgen(f)$ as a projection that ranges implicitly over all possible rates of convergence, that is, over $\N^{\N}$. If a single function controls the rates, the projection is taken only along the compact space $X$, so it maps closed sets to closed sets.

\begin{proof}[Proof of Theorem~\ref{thm:B}]
Let $g$ be as in Definition~\ref{def:rates}. For $j_0\ge1$ let
\begin{multline*}
\mathcal R_{j_0}=\Big\{(x,\mu)\in X\times\M(f):\ d(A_m(x),\mu)\le\tfrac1j\\
\text{ for all } j\ge j_0\text{ and all } m\ge g(j)\Big\}.
\end{multline*}
Each condition $d(A_m(x),\mu)\le1/j$ defines a closed set, since $A_m$ and $d$ are continuous; hence $\mathcal R_{j_0}$ is closed. As $X$ is compact, its projection $\mathcal K_{j_0}$ onto $\M(f)$ is closed. If $(x,\mu)\in\mathcal R_{j_0}$, then $d(A_m(x),\mu)\le1/j$ for all $m\ge g(j)$ and every $j\ge j_0$, so $x\in G_\mu(f)$ and $\mathcal K_{j_0}\subseteq\Mgen(f)$. Conversely, by hypothesis every $\mu\in\Mgen(f)$ lies in some $\mathcal K_{j_0}$. Therefore $\Mgen(f)=\bigcup_{j_0\ge1}\mathcal K_{j_0}$ is a countable union of closed sets.
\end{proof}

\begin{remark}\label{rem:rates}
Without any hypothesis the same argument shows that $\Mgen(f)=\bigcup\mathcal K_{j_0}(g)$, the union over all $g\in\N^{\N}$ and $j_0\ge1$ of the closed sets constructed above; this union is in general uncountable. The hypothesis of Theorem~\ref{thm:B} holds, for instance, in the following cases.
\begin{enumerate}[(a)]
\item $\Mgen(f)$ is countable, say $\Mgen(f)=\{\mu_k:k\ge1\}$. Choose $x_k\in G_{\mu_k}(f)$ and $N^{(k)}_j$ with $d(A_m(x_k),\mu_k)\le1/j$ for $m\ge N^{(k)}_j$, and set $g(j)=\max_{k\le j}N^{(k)}_j$; then $\mu_k$ satisfies the condition with $j_0=k$. This covers Examples~\ref{ex:Z} and~\ref{ex:T}.
\item The empirical measures converge uniformly, as in Example~\ref{ex:classical}(4): a single $g$ works with $j_0=1$.
\item $\Mgen(f)$ is the union of a family of Dirac measures at fixed points, for which $d(A_m(x),\delta_x)=0$ for all $m$, and of countably many further measures as in (a). This covers Examples~\ref{ex:disc}--\ref{ex:closure}; in Example~\ref{ex:circles}, $\Mgen(f)$ is uncountable and not closed.
\end{enumerate}
By contrast, the hypothesis fails in the systems of Theorem~\ref{thm:E} whenever $A$ is not an $F_\sigma$ set, for instance in Corollary~\ref{cor:Gdelta}.
\end{remark}

\section{Proof of Theorem~\ref{thm:C}}\label{sec:C}
\noindent Part~(i) of Theorem~\ref{thm:C} is a short approximation argument. The substance is part~(ii), whose idea we describe first; we then prove two elementary lemmas that make it precise, and finally give the proof.

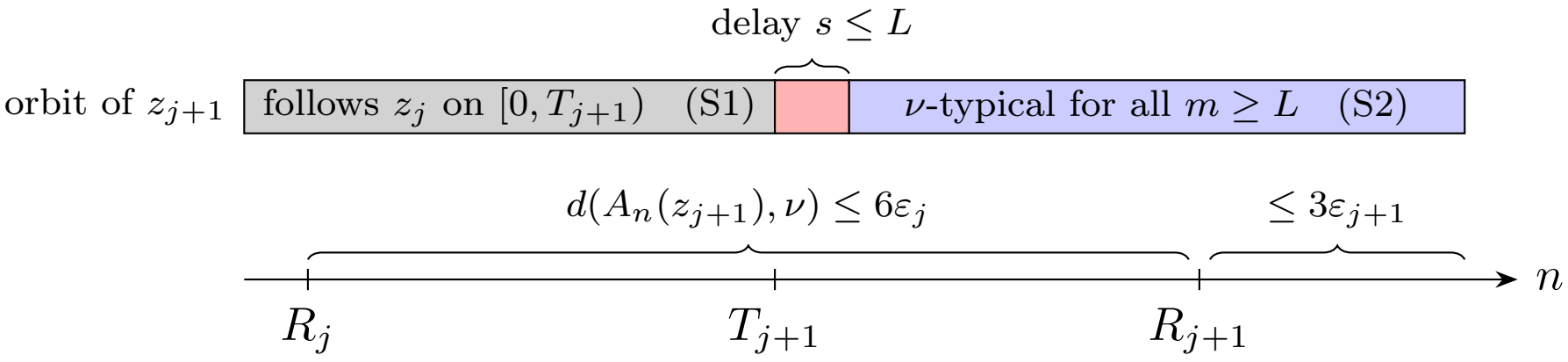
\begin{figure}[ht]
\centering
\begin{tikzpicture}[x=0.8cm,y=1cm,>=Stealth]
  \node[left] at (0,1.3) {\scriptsize orbit of $z_{j+1}$};
  \fill[gray!35] (0,1.1) rectangle (5,1.5);
  \draw (0,1.1) rectangle (5,1.5);
  \node at (2.5,1.3) {\scriptsize follows $z_j$ on $[0,T_{j+1})$ \; (S1)};
  \fill[red!30] (5,1.1) rectangle (5.7,1.5);
  \draw (5,1.1) rectangle (5.7,1.5);
  \fill[blue!20] (5.7,1.1) rectangle (11.5,1.5);
  \draw (5.7,1.1) rectangle (11.5,1.5);
  \node at (8.6,1.3) {\scriptsize $\nu$-typical for all $m\ge L$ \; (S2)};
  \draw[decorate,decoration={brace,amplitude=3pt}] (5,1.55) -- (5.7,1.55) node[midway,above=3pt] {\scriptsize delay $s\le L$};
  \draw[->] (0,0) -- (12,0) node[right] {\small $n$};
  \foreach \x/\l in {0.6/{$R_j$},5/{$T_{j+1}$},9/{$R_{j+1}$}} {
    \draw (\x,0.08) -- (\x,-0.08) node[below] {\small \l};
  }
  \draw[decorate,decoration={brace,amplitude=3pt}] (0.6,0.15) -- (8.9,0.15)
     node[midway,above=3pt] {\scriptsize $d(A_n(z_{j+1}),\nu)\le 6\varepsilon_j$};
  \draw[decorate,decoration={brace,amplitude=3pt}] (9.1,0.15) -- (11.5,0.15)
     node[midway,above=3pt] {\scriptsize $\le 3\varepsilon_{j+1}$};
\end{tikzpicture}
\caption{One step of the construction in the proof of Theorem~\ref{thm:C}(ii) (not to scale).}\label{fig:C}
\end{figure}

\medskip
\noindent\emph{Idea of the proof of (ii).} Fix  $\varepsilon_j=2^{-j}$ and closeness parameters $\delta_j\to0$ with $\sum_j\delta_j<\infty$. We construct $z\in G_\nu(f)$ as the limit of points $z_0=x_0,z_1,z_2,\dots$ such that $z_j$ is already $3\varepsilon_j$-typical from some scale $R_j$ on, that is, $d(A_n(z_j),\nu)\le3\varepsilon_j$ for all $n\ge R_j$ (for $j=0$ take $R_0=1$, which is trivial because $d\le2$). The point $z_{j+1}$ is obtained from $z_j$ in three steps (Figure~\ref{fig:C}). 
First we fix $L=L(\nu,\varepsilon_{j+1},\delta_{j+1})$ as in Definition~\ref{def:SG}; then we choose $T_{j+1}\ge R_j$ very large compared with $L$; and finally we set $R_{j+1}\approx2T_{j+1}/\varepsilon_{j+1}$, the scale from which $z_{j+1}$ is in turn $3\varepsilon_{j+1}$-typical.

\emph{Shadowing.} For the first $T_{j+1}$ steps, the orbit of $z_{j+1}$ stays $\delta_{j+1}$-close to the orbit of $z_j$. Hence $A_n(z_{j+1})$ is close to $A_n(z_j)$ for $n\le T_{j+1}$, and therefore close to $\nu$ as soon as $n\ge R_j$.

\emph{Delay.} Strong generation lets the orbit leave that of $z_j$ and, after $s\le L$ further steps, reach a point $w=f^{T_{j+1}+s}(z_{j+1})$ whose empirical measures at every scale $m\ge L$ are $\varepsilon_{j+1}$-close to $\nu$. These $s$ steps are the only part of the orbit that we do not control, but $L$ does not depend on $z_j$ or $T_{j+1}$, and we take $T_{j+1}\ge4L/\varepsilon_{j+1}$; so the delay has weight at most $L/T_{j+1}\le\varepsilon_{j+1}/4$ in $A_n$.

\emph{Dilution.} By \eqref{eq:split}, for $n>T_{j+1}$ the measure $A_n(z_{j+1})$ is a convex combination of the head $A_{T_{j+1}}(z_{j+1})$ (weight $T_{j+1}/n$), the delay, and a $\nu$-typical tail. The head is only $O(\varepsilon_j)$-good, so for $R_j\le n<R_{j+1}$ we obtain accuracy $6\varepsilon_j$; but for $n\ge R_{j+1}$ the head has weight at most $\varepsilon_{j+1}/2$, the tail dominates, and the accuracy improves to $3\varepsilon_{j+1}$.

Finally, $\rho(z_{j+1},z_j)<\delta_{j+1}$ with $\sum\delta_j<\infty$, so $z_j\to z$; moreover $z$ still shadows $z_{j+1}$ up to time $T_{j+2}\ge R_{j+1}$, so $A_n(z)$ is close to $A_n(z_{j+1})$ for $R_j\le n<R_{j+1}$. Since these windows cover $[1,\infty)$ and $\varepsilon_j\to0$, we get $A_n(z)\to\nu$. This is the mechanism of Sigmund's proof under specification, with the global gluing property replaced by the single-measure property (S1)--(S2).

The two lemmas below make the three steps precise: Lemma~\ref{lem:track} controls the shadowing, and Lemma~\ref{lem:concat} controls the delay and the dilution.

\medskip
For $\eta>0$ let
\[
\varpi(\eta)=\sum_{k\ge1}2^{-k}\sup\{|\varphi_k(a)-\varphi_k(b)|:\ \rho(a,b)\le\eta\}.
\]
By uniform continuity and dominated convergence, $\varpi$ is non-decreasing and $\varpi(\eta)\to0$ as $\eta\to0$.

\begin{lemma}\label{lem:track}
If $z,z'\in X$, $T\in\N$ and $\eta>0$ satisfy $\rho(f^kz,f^kz')\le\eta$ for $0\le k<T$, then $d(A_n(z),A_n(z'))\le\varpi(\eta)$ for $1\le n\le T$.
\end{lemma}

\begin{proof}
For each $k$ and $1\le n\le T$,
$\big|\int\varphi_k\,dA_n(z)-\int\varphi_k\,dA_n(z')\big|\le\frac1n\sum_{i<n}|\varphi_k(f^iz)-\varphi_k(f^iz')|\le\sup_{\rho(a,b)\le\eta}|\varphi_k(a)-\varphi_k(b)|$. Multiply by $2^{-k}$ and sum over $k$.
\end{proof}

\begin{lemma}\label{lem:concat}
Let $z\in X$, $\mu,\nu\in\M(X)$, $T,L\in\N$, $s\in\{0,\dots,L\}$ and $\eps>0$ be such that $d(A_m(f^{T+s}z),\nu)<\eps$ for every $m\ge L$. Then for every $n>T$,
\[
d(A_n(z),\mu)\le\frac Tn\,d(A_T(z),\mu)+\frac{4L}T+\eps+d(\nu,\mu).
\]
\end{lemma}

\begin{proof}
If $T<n<T+s+L$, then $0<n-T<2L$, and by \eqref{eq:split}, \eqref{eq:convex} and $d\le2$,
\[
d(A_n(z),\mu)\le\frac Tn\,d(A_T(z),\mu)+\frac{2(n-T)}n\le\frac Tn\,d(A_T(z),\mu)+\frac{4L}T .
\]
If $n\ge T+s+L$, write $n=T+s+m$ with $m\ge L$. Applying \eqref{eq:split} twice,
$A_n(z)=\frac TnA_T(z)+\frac snA_s(f^Tz)+\frac mnA_m(f^{T+s}z)$, where the middle term is absent if $s=0$. By \eqref{eq:convex} and $d\le2$,
\[
d(A_n(z),\mu)\le\frac Tn\,d(A_T(z),\mu)+\frac{2s}n+\frac mn\big(d(A_m(f^{T+s}z),\nu)+d(\nu,\mu)\big),
\]
which is bounded by the right-hand side because $s\le L$ and $n>T$.
\end{proof}

\begin{proof}[Proof of Theorem~\ref{thm:C}]
\emph{(i) $\SG(f)$ is closed.} Let $\mu\in\cl{\SG(f)}$, and let $\eps,\delta>0$. Choose $\nu\in\SG(f)$ with $d(\nu,\mu)<\eps/2$ and put $L(\mu,\eps,\delta)=L(\nu,\eps/2,\delta)$. For $x\in X$ and $T\in\N$, the points $z$ and $s\le L$ given by the definition for $\nu$ satisfy (S1) and $d(A_m(f^{T+s}z),\mu)<\eps/2+\eps/2=\eps$ for $m\ge L$, which is (S2) for $\mu$.

\smallskip
\emph{(ii) Strongly generated measures have dense sets of generic points.} Let $\nu\in\SG(f)$, $x_0\in X$ and $\eta>0$. We construct $z\in G_\nu(f)$ with $\rho(z,x_0)\le\eta$. Put $\eps_j=2^{-j}$ for $j\ge0$ and $\delta_0=\eta$, and choose recursively $\delta_{j+1}\in(0,\delta_j/2]$ with $\varpi(2\delta_{j+1})\le\eps_{j+1}$. Let $z_0=x_0$ and $T_0=R_0=1$. We construct points $z_j\in X$ and integers $R_j\le T_{j+1}<R_{j+1}$ such that for every $j\ge0$:
\begin{align}
&d(A_n(z_j),\nu)\le3\eps_j\qquad\text{for all } n\ge R_j,\label{eq:tail}\\
&\rho(f^kz_{j+1},f^kz_j)<\delta_{j+1}\qquad\text{for } 0\le k<T_{j+1},\label{eq:shadow}\\
&d(A_n(z_{j+1}),\nu)\le6\eps_j\qquad\text{for } R_j\le n<R_{j+1}.\label{eq:block}
\end{align}
For $j=0$, \eqref{eq:tail} holds because $d\le2$.

Assume $z_j$ and $R_j$ satisfy \eqref{eq:tail}. Let $L=L(\nu,\eps_{j+1},\delta_{j+1})$ and choose $T_{j+1}\ge\max\{R_j,4L/\eps_{j+1}\}$. Applying Definition~\ref{def:SG} to $x=z_j$, $T=T_{j+1}$ and $\delta=\delta_{j+1}$ we obtain $z_{j+1}$ and $s\le L$ satisfying \eqref{eq:shadow} and $d(A_m(f^{T_{j+1}+s}z_{j+1}),\nu)<\eps_{j+1}$ for $m\ge L$. Put $R_{j+1}=\lceil2T_{j+1}/\eps_{j+1}\rceil>T_{j+1}$.

If $R_j\le n\le T_{j+1}$, then Lemma~\ref{lem:track}, \eqref{eq:shadow} and \eqref{eq:tail} give
\[
d(A_n(z_{j+1}),\nu)\le d(A_n(z_j),\nu)+\varpi(\delta_{j+1})\le3\eps_j+\eps_{j+1}.
\]
If $n>T_{j+1}$, Lemma~\ref{lem:concat} with $\mu=\nu$ and the previous estimate for $n=T_{j+1}$ give
\[
d(A_n(z_{j+1}),\nu)\le(3\eps_j+\eps_{j+1})+\eps_{j+1}+\eps_{j+1}\le6\eps_j,
\]
which proves \eqref{eq:block}. If $n\ge R_{j+1}$, Lemma~\ref{lem:concat} with $d(A_{T_{j+1}}(z_{j+1}),\nu)\le2$ gives
\[
d(A_n(z_{j+1}),\nu)\le\frac{2T_{j+1}}n+\frac{4L}{T_{j+1}}+\eps_{j+1}\le3\eps_{j+1},
\]
which is \eqref{eq:tail} for $j+1$.

By \eqref{eq:shadow} with $k=0$, $\rho(z_{j+1},z_j)<\delta_{j+1}\le2^{-(j+1)}\eta$. Hence $z_j\to z$ with $\rho(z,x_0)\le\eta$. Fix $j\ge0$ and $0\le k<T_{j+2}$. For $l\ge j+2$ we have $T_l\ge T_{j+2}>k$, so by \eqref{eq:shadow},
$\rho(f^kz_l,f^kz_{j+1})<\sum_{i\ge j+2}\delta_i\le2\delta_{j+2}$. Letting $l\to\infty$ gives $\rho(f^kz,f^kz_{j+1})\le2\delta_{j+2}$, and Lemma~\ref{lem:track} yields $d(A_n(z),A_n(z_{j+1}))\le\varpi(2\delta_{j+2})\le\eps_{j+2}$ for $1\le n\le T_{j+2}$. Since $R_{j+1}\le T_{j+2}$, \eqref{eq:block} gives
\[
d(A_n(z),\nu)\le6\eps_j+\eps_{j+2}\le7\eps_j\qquad\text{for } R_j\le n<R_{j+1}.
\]
The intervals $[R_j,R_{j+1})$ cover $[1,\infty)$ and $\eps_j\to0$, so $A_n(z)\to\nu$, that is, $z\in G_\nu(f)$.

The last assertion of the theorem follows from (i) and (ii).
\end{proof}

\begin{proof}[Proof of Corollaries~\ref{cor:C1} and~\ref{cor:C2}]
By Theorem~\ref{thm:C}, $\SG(f)\subseteq\Mgen(f)$ and $\SG(f)$ is closed. If $\SG(f)$ is dense in $\Mgen(f)$, then $\Mgen(f)\subseteq\cl{\SG(f)}=\SG(f)\subseteq\Mgen(f)$, which proves Corollary~\ref{cor:C1}. If $\SG(f)$ is dense in $\M(f)$, then $\SG(f)=\M(f)$, and Theorem~\ref{thm:C}(ii) gives Corollary~\ref{cor:C2}.
\end{proof}

\begin{remark}\label{rem:SG}
Strongly generated is strictly stronger than generated, and ergodic measures need not be strongly generated. For example, let $X=\{0,1\}$ with $f=\mathrm{id}$ and $\nu=\delta_0$: then $\nu$ is ergodic and generated, but $G_\nu(f)=\{0\}$ is not dense, so $\nu\notin\SG(f)$ by Theorem~\ref{thm:C}(ii). Hence Corollary~\ref{cor:C2} does not answer Question~\ref{q:GK}. In Example~\ref{ex:T} with $T=\Q\cap(0,1)$, the set $\SG(f)\subseteq\Mgen(f)$ is closed and countable, hence nowhere dense in $\M(f)$, although $\Mgen(f)$ is dense; thus neither corollary applies there. On the other hand, a non-ergodic measure can be strongly generated, by Remark~\ref{rem:spec}.
\end{remark}

\begin{remark}\label{rem:spec}
Suppose $f$ has the specification property in the following form: for every $\eta>0$ there is $M(\eta)\in\N$ such that any two orbit segments separated by a gap of $M(\eta)$ are $\eta$-traced by some point. Then $\Mgen(f)=\SG(f)$. Indeed, let $y\in G_\nu(f)$ and $\eps,\delta>0$. Choose $\eta<\delta$ with $\varpi(\eta)<\eps/2$, choose $L_0$ with $d(A_m(y),\nu)<\eps/2$ for $m\ge L_0$, and let $L=\max\{L_0,M(\eta)\}$. Given $x$ and $T$, for each $R$ there is a point that $\eta$-traces $x$ on $[0,T)$ and $y$ on $[T+M(\eta),T+M(\eta)+R)$. An accumulation point $z$ of these points as $R\to\infty$ satisfies (S1), and $\rho(f^{T+M(\eta)+k}z,f^ky)\le\eta$ for all $k\ge0$; by Lemma~\ref{lem:track}, (S2) holds with $s=M(\eta)$. Under specification the ergodic measures are dense in $\M(f)$ \cite{Sig74}, so $\SG(f)\supseteq\Merg(f)$ is dense and Corollary~\ref{cor:C2} gives that every invariant measure is strongly generated, hence has generic points: this is the second part of Sigmund's theorem.
\end{remark}

\section{Pointwise generic systems}\label{sec:pointwise}

Recall that $(X,f)$ is \emph{pointwise generic} if every point is generic for some invariant measure, and \emph{pointwise ergodic} if every point is generic for an ergodic measure. For a pointwise generic system we write
\[
A(x)=\lim_{n\to\infty}A_n(x)\in\M(f),\qquad x\in X .
\]
The identity map and, by Oxtoby's theorem below, every uniquely ergodic system are pointwise ergodic. Pointwise ergodic systems may nevertheless be complicated; in particular they may have positive topological entropy \cite{DW20}; see also \cite{KW81}. Pointwise genericity passes to subsystems (restrictions to compact invariant sets) and to factors, since $\pi(x)$ is generic for $\pi_*\mu$ whenever $x$ is generic for $\mu$. It does not pass to extensions, since every system is an extension of a one-point system.

\begin{theorem}[Oxtoby {\cite[(5.3)]{Ox52}}]\label{thm:Oxtoby}
For a TDS $(X,f)$ the following are equivalent:
\begin{enumerate}[(i)]
\item $(X,f)$ is uniquely ergodic;
\item $A_n(x)$ converges for every $x\in X$, and the limit does not depend on $x$;
\item for every $\varphi\in C(X)$, the averages $\frac1n\sum_{j<n}\varphi(f^jx)$ converge uniformly on $X$ to a constant.
\end{enumerate}
\end{theorem}

\begin{proof}
(i)$\Rightarrow$(iii). Let $\mu$ be the unique invariant measure and $\varphi\in C(X)$. If the averages do not converge uniformly to $\int\varphi\,d\mu$, there are $\eps>0$, integers $n_k\to\infty$ and points $x_k$ with $|\int\varphi\,dA_{n_k}(x_k)-\int\varphi\,d\mu|\ge\eps$. Along a subsequence $A_{n_k}(x_k)$ converges to some $\nu\in\M(X)$, which is invariant because $|\int\psi\circ f\,dA_n(x)-\int\psi\,dA_n(x)|\le2\|\psi\|/n$ for all $\psi\in C(X)$. Thus $\nu=\mu$, contradicting $|\int\varphi\,d\nu-\int\varphi\,d\mu|\ge\eps$.
(iii)$\Rightarrow$(ii) is immediate. (ii)$\Rightarrow$(i): let $\mu$ be the common limit of $A_n(x)$, which is invariant, and let $\nu\in\M(f)$. For $\varphi\in C(X)$, invariance gives $\int A_n\varphi\,d\nu=\int\varphi\,d\nu$, while $A_n\varphi\to\int\varphi\,d\mu$ pointwise and boundedly; by dominated convergence $\int\varphi\,d\nu=\int\varphi\,d\mu$. Hence $\nu=\mu$.
\end{proof}

More generally, $A_n$ converges uniformly on $X$ if and only if $(X,f)$ is weakly mean equicontinuous, and then $A$ is continuous \cite{ZZ20,DW20}.

\subsection{The empirical-measure map}
The following proposition is the key tool for transitive and minimal systems.

\begin{proposition}\label{prop:baire}
Let $(X,f)$ be pointwise generic.
\begin{enumerate}[(a)]
\item $A\colon X\to\M(f)$ is of Baire class~1. Consequently $G_\mu(f)=A^{-1}(\{\mu\})$ is a $G_\delta$ set for every $\mu$, and the set $C(A)$ of continuity points of $A$ is a dense $G_\delta$ subset of $X$.
\item $A\circ f=A$.
\item If $y\in X$ and $x_0\in C(A)\cap\cl{\Orb(y)}$, then $A(y)=A(x_0)$. In particular, if $Tr(f)\ne\emptyset$, then $A$ is constant on $Tr(f)\cup C(A)$.
\end{enumerate}
\end{proposition}

\begin{proof}
(a) $A$ is the pointwise limit of the continuous maps $A_n$ with values in the separable metric space $\M(X)$, hence it is of Baire class~1. Preimages of closed sets under Baire class~1 maps are $G_\delta$, and the set of continuity points of such a map defined on a Polish space is a dense $G_\delta$ \cite[Section~24.B]{Kec}.
(b) This is Lemma~\ref{lem:omega}(a).
(c) Choose $n_i$ with $f^{n_i}y\to x_0$. By (b), $A(f^{n_i}y)=A(y)$ for all $i$, and by continuity of $A$ at $x_0$, $A(f^{n_i}y)\to A(x_0)$. If $y\in Tr(f)$, then $\cl{\Orb(y)}=X\supseteq C(A)\ne\emptyset$, so $A(y)=A(x_0)$ for every $x_0\in C(A)$ and every $y\in Tr(f)$.
\end{proof}

\begin{corollary}\label{cor:transitive}
Let $(X,f)$ be pointwise generic and transitive. Then there is a measure $\mu_0$ such that $G_{\mu_0}(f)\supseteq Tr(f)\cup C(A)$; in particular $G_{\mu_0}(f)$ is residual, and $G_\mu(f)$ is meager for every generated measure $\mu\ne\mu_0$.
\end{corollary}

\begin{proof}
By Proposition~\ref{prop:baire}(c), $A$ is constant, say equal to $\mu_0$, on $Tr(f)\cup C(A)$, which is residual since $C(A)$ is a dense $G_\delta$ by Proposition~\ref{prop:baire}(a). Every $G_\mu(f)$ with $\mu\ne\mu_0$ is disjoint from this set, hence meager.
\end{proof}

\begin{corollary}[minimal systems]\label{cor:minimal}
For a minimal system $(X,f)$ the following are equivalent: (i) $(X,f)$ is uniquely ergodic; (ii) $(X,f)$ is pointwise ergodic; (iii) $(X,f)$ is pointwise generic.
\end{corollary}

\begin{proof}
(i)$\Rightarrow$(ii) is contained in Theorem~\ref{thm:Oxtoby}, and (ii)$\Rightarrow$(iii) is trivial. For (iii)$\Rightarrow$(i), every point of a minimal system is transitive, so $A$ is constant by Proposition~\ref{prop:baire}(c), and Theorem~\ref{thm:Oxtoby} gives unique ergodicity.
\end{proof}

\subsection{Systems with finite non-wandering set}

\begin{proposition}\label{prop:finiteOmega}
If $\Omega(f)$ is finite, then $f$ is pointwise ergodic and $\Mgen(f)=\Merg(f)$ is finite.
\end{proposition}

\begin{proof}
Let $x\in X$. Since $\omega(x)\subseteq\Omega(f)$ is finite, Proposition~\ref{prop:finite-omega} shows that $\omega(x)$ is a periodic orbit and that $x$ is generic for the corresponding periodic measure, which is ergodic. Every invariant measure is supported on $\Omega(f)$, so there are only finitely many ergodic measures.
\end{proof}

The proposition applies to Morse--Smale diffeomorphisms. For such systems $G_\mu(f)$, $\mu\in\Merg(f)$, is the basin of the corresponding periodic orbit, and $A$ takes finitely many values, so $A$ is continuous exactly on $\bigcup_{\mu}\interior G_\mu(f)$. This can be a proper subset of $X$: for $f(x)=x^2$ on $[0,1]$ we have $\Omega(f)=\{0,1\}$, $A=\delta_0$ on $[0,1)$ and $A(1)=\delta_1$, so $A$ is discontinuous at $1$ and $f$ is not weakly mean equicontinuous.

The finiteness of $\Omega(f)$ is essential. For the identity on $\{0\}\cup\{1/n:n\ge1\}$ the set $\Omega(f)$ is countably infinite and $\Mgen(f)=\Merg(f)$ is infinite. In the subshifts $X_T$ of Example~\ref{ex:T}, $\Omega(\sigma|_{X_T})=Z$ is countably infinite, and the system is pointwise generic but not pointwise ergodic. (A cylinder containing a complete block $0^{a_k}1^{b_k}$ of $x^{(j)}$ contains a single point of each orbit, since $(a_k,b_k)$ determines $k$, and contains no point of $Z$; hence the points of the orbits are wandering. Conversely, the points of $Z$ are non-wandering, because the cylinder $[0^a1^L]$ is visited by $\sigma^m(x^{(j)})$ for infinitely many $m$, and similarly for the other points of $Z$.)

\subsection{Proof of Theorem~\ref{thm:D}}\label{subsec:proofD}

\noindent\emph{Idea of the proof.} Choose a continuous function $\varphi$ whose integral is large for $\mu_1$ and negative for $\mu_2$. Inside $W$, the points having some late time $n$ with $A_n\varphi>1$ form an open set, and it is dense because it contains the generic points of $\mu_1$; the same holds for $A_n\varphi<0$ and $\mu_2$. By Baire's theorem the points that satisfy both conditions for infinitely many $n$ form a residual set, and along such a point the averages of $\varphi$ oscillate.

\begin{proof}[Proof of Theorem~\ref{thm:D}]
We adapt the proof of \cite[Theorem~1.1]{DW24}. Since $\mu_1\ne\mu_2$, there is $\psi\in C(X)$ with $a=\int\psi\,d\mu_1\ne b=\int\psi\,d\mu_2$; we may assume $a>b$. The function $\varphi=\frac{2(\psi-b)}{a-b}-\frac12\in C(X)$ satisfies $\int\varphi\,d\mu_1=\frac32>1$ and $\int\varphi\,d\mu_2=-\frac12<0$. Let $W=\interior(\cl{G_{\mu_1}(f)}\cap\cl{G_{\mu_2}(f)})\ne\emptyset$ and, for $N\ge1$,
\begin{align*}
E_N&=\{x\in W:\ A_n\varphi(x)>1\text{ for some } n>N\},\\
F_N&=\{x\in W:\ A_n\varphi(x)<0\text{ for some } n>N\},
\end{align*}
where $A_n\varphi(x)=\frac1n\sum_{j<n}\varphi(f^jx)$. Both sets are open, because $W$ is open and $A_n\varphi$ is continuous. We claim that they are dense in $W$. Let $V\subseteq W$ be a nonempty open set. Since $V\subseteq\cl{G_{\mu_1}(f)}$, there is $x\in V\cap G_{\mu_1}(f)$, and $A_n\varphi(x)\to\int\varphi\,d\mu_1>1$, so $x\in E_N$. Hence $E_N$ is dense in $W$; the same argument with $\mu_2$ shows that $F_N$ is dense. As $W$ is an open subset of a compact metric space, it is a Baire space, so $B=\bigcap_N(E_N\cap F_N)$ is residual in $W$. For $x\in B$,
\[
\limsup_nA_n\varphi(x)\ge1\qquad\text{and}\qquad\liminf_nA_n\varphi(x)\le0,
\]
so $(A_n(x))_n$ does not converge; in particular $x$ is not generic for any measure.

Finally, suppose $G_{\mu_i}(f)\cap\supp\mu_i\ne\emptyset$ for $i=1,2$. By Lemma~\ref{lem:omega}(c), $\supp\mu_i\subseteq\cl{G_{\mu_i}(f)}$, so $\interior(\supp\mu_1\cap\supp\mu_2)\subseteq W$.
\end{proof}

\begin{corollary}\label{cor:disjoint}
Let $(X,f)$ be pointwise generic and let $\mu\ne\nu$ be generated measures. Then $\interior(\cl{G_\mu(f)}\cap\cl{G_\nu(f)})=\emptyset$. In particular, $\interior(\supp\mu\cap\supp\nu)=\emptyset$ for any two distinct ergodic measures $\mu,\nu$.
\end{corollary}

\begin{corollary}\label{cor:fullsupport}
Let $(X,f)$ be pointwise generic and suppose that some invariant measure $\mu_1$ has full support. If $(X,f)$ is not uniquely ergodic, then $\Mgen(f)\ne\M(f)$.
\end{corollary}

\begin{proof}
Suppose that $\Mgen(f)=\M(f)$ and pick $\mu_2\ne\mu_1$. The measure $\nu=\frac12(\mu_1+\mu_2)$ has full support and $\nu\ne\mu_1$. Both measures are generated; by Lemma~\ref{lem:omega}(c), $\cl{G_{\mu_1}(f)}=\cl{G_\nu(f)}=X$, which contradicts Corollary~\ref{cor:disjoint}.
\end{proof}

\section{Proof of Theorem~\ref{thm:E}: non-Borel sets of generated measures}\label{sec:E}

The idea is to build subshifts whose points $x^{(\gamma)}$ depend continuously on a parameter $\gamma$ in the Cantor space, and are generic exactly when $\gamma$ lies in a prescribed $G_\delta$ set. 

The empirical frequency of the symbol $0$ along $x^{(\gamma)}$ is determined by the frequencies of zeros in successive periodic segments, and the point is generic if and only if these frequencies converge.

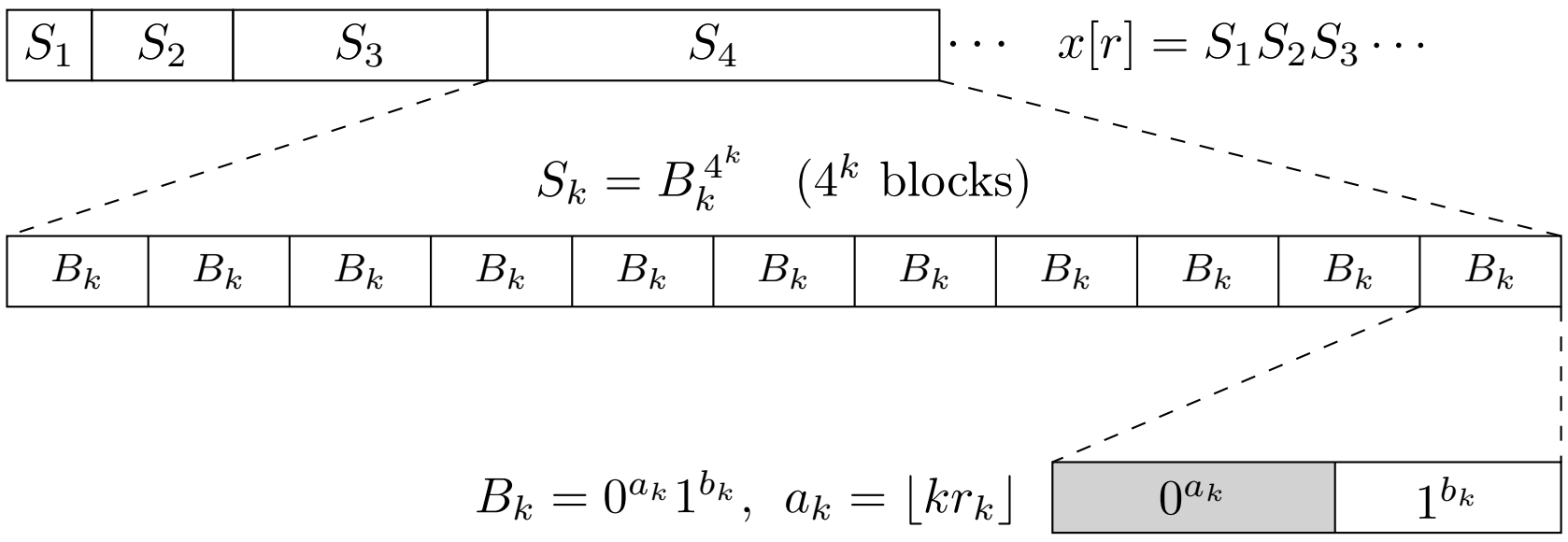
\begin{figure}[ht]
\centering
\begin{tikzpicture}[x=1cm,y=1cm,>=Stealth]
  \foreach \x/\w/\l in {0/0.6/{$S_1$},0.6/1.0/{$S_2$},1.6/1.8/{$S_3$},3.4/3.2/{$S_4$}} {
    \draw (\x,2) rectangle (\x+\w,2.5);
    \node at (\x+\w/2,2.25) {\small \l};
  }
  \node at (6.9,2.25) {$\cdots$};
  \node[right] at (7.3,2.25) {\small $x[r]=S_1S_2S_3\cdots$};
  \draw[dashed] (3.4,2) -- (0,0.9);
  \draw[dashed] (6.6,2) -- (11,0.9);
  \draw (0,0.4) rectangle (11,0.9);
  \foreach \i in {1,2,3,4,5,6,7,8,9,10} { \draw (\i,0.4) -- (\i,0.9); }
  \foreach \i in {0,...,10} { \node at (\i+0.5,0.65) {\scriptsize $B_k$}; }
  \node[above] at (5.5,0.95) {\small $S_k=B_k^{\,4^k}$ \; ($4^k$ blocks)};
  \draw[dashed] (10,0.4) -- (7.4,-0.7);
  \draw[dashed] (11,0.4) -- (11,-0.7);
  \fill[gray!35] (7.4,-1.2) rectangle (9.4,-0.7);
  \draw (7.4,-1.2) rectangle (11,-0.7);
  \draw (9.4,-1.2) -- (9.4,-0.7);
  \node at (8.4,-0.95) {\small $0^{a_k}$};
  \node at (10.2,-0.95) {\small $1^{b_k}$};
  \node[left] at (7.3,-0.95) {\small $B_k=0^{a_k}1^{b_k}$,\; $a_k=\lfloor kr_k\rfloor$};
\end{tikzpicture}
\caption{The word $x[r]$ in the proof of Theorem~\ref{thm:E} (not to scale). Along the segment $S_k$ the frequency of zeros is close to $r_k$, so $x[r]$ is generic if and only if $(r_k)$ converges.}\label{fig:E}
\end{figure}

\subsection{Concatenations of periodic segments}
Let $r=(r_k)_{k\ge1}$ with $r_k\in[\frac18,\frac58]$. For $k\ge1$ let
\begin{gather*}
a_k=\lfloor kr_k\rfloor,\quad b_k=k-a_k,\quad B_k=0^{a_k}1^{b_k},\quad S_k=B_k^{\,4^k},\\
\ell_k=k4^k,\quad P_k=\ell_1+\dots+\ell_k,
\end{gather*}
with $P_0=0$, and define $x[r]=S_1S_2S_3\cdots\in\Sigma_2$. 
The $k$-th \emph{periodic segment} $S_k$ has period $k$ and length $\ell_k$, and consists of $4^k$ blocks. Since $\sum_{l<k}l4^l<k4^k/3$,
\begin{equation}\label{eq:geom}
P_{k-1}<\frac{\ell_k}3,\qquad\text{hence}\qquad P_k<\frac43\ell_k .
\end{equation}
Moreover $\frac k8-1<a_k\le\frac{5k}8$ and $b_k\ge\frac{3k}8$; in particular $a_k\ge1$ for $k\ge8$.

\begin{lemma}[Frequency lemma]\label{lem:stage}
Let $x=x[r]$.
\begin{enumerate}[(a)]
\item For $k\ge2$, $0\le h<\ell_k$ and $n=P_{k-1}+h$,
\[
\Big|\occ_n(x,0)-\sum_{l<k}r_l\ell_l-r_kh\Big|\le\frac{8n}{k-1}\qquad\text{and}\qquad\occ_n(x,01)\le\frac{16n}{3(k-1)}.
\]
\item For $k\ge8$ and $m\ge P_{k-1}$, the point $\sigma^m(x)$ is $\lfloor k/8\rfloor$-sparse. Moreover $\sigma^m(x)\notin Z$ for every $m\ge0$.
\item For every $m\ge0$, $\sigma^m(x)$ is generic for some invariant measure if and only if $(r_k)$ converges; in that case it is generic for $\mu_t$ with $t=\lim_kr_k$.
\end{enumerate}
\end{lemma}

\begin{proof}
(a) The segment $S_l$ has $4^la_l$ zeros, and $|a_l-lr_l|<1$ gives $|4^la_l-r_l\ell_l|<4^l$. Write $h=qk+u$ with $0\le u<k$; then $q\le4^k-1$. The first $h$ symbols of $S_k$ consist of $q$ full blocks, with $qa_k$ zeros, and $u$ further symbols, with between $0$ and $u$ zeros. Since $|qa_k-qkr_k|<q<4^k$ and $0\le r_ku\le u<k$, the number of zeros among them differs from $r_kh$ by less than $4^k+k$. Adding up, the total error is less than $\sum_{l\le k}4^l+k<\frac43 4^k+k\le2\cdot4^k$. Since $n\ge P_{k-1}\ge\ell_{k-1}=(k-1)4^{k-1}$, we have $2\cdot4^k\le8n/(k-1)$. For the second estimate, every block ends with $1$, so every occurrence of $01$ lies inside a block, and each block contains at most one; the first $n$ symbols meet at most $\sum_{l\le k}4^l<\frac434^k\le\frac{16n}{3(k-1)}$ blocks.

(b) For $l\ge8$ every block $0^{a_l}1^{b_l}$ has $a_l,b_l\ge1$, so it contains a switch, and runs do not merge across blocks. If $m\ge P_{k-1}$ and $s\ge m$ is a switch, the run following $s$ lies in a segment $S_l, \, l\ge k$, hence has length at least $\min\{a_l,b_l\}\ge\lfloor l/8\rfloor\ge\lfloor k/8\rfloor$.

(c) Since $[0]$ is clopen and $|\occ_n(\sigma^mx,w)-\occ_n(x,w)|\le m$ for all words $w$, it suffices to treat $m=0$.

Suppose $r_k\to t$. Given $\eps>0$ choose $k_1$ with $|r_l-t|<\eps$ for $l\ge k_1$. For $n=P_{k-1}+h$ with $k>k_1$, the weights $\ell_1,\dots,\ell_{k-1},h$ add up to $n$, so by (a)
\[
\Big|\frac{\occ_n(x,0)}n-t\Big|\le\frac{P_{k_1}}n+\eps+\frac8{k-1}.
\]
Hence $\occ_n(x,0)/n\to t$; by (a) also $\occ_n(x,01)/n\to0$. Proposition~\ref{prop:criterion} shows that $x$ is generic for $\mu_t$.

Conversely, suppose $A_n(x)\to\nu$ for some $\nu\in\M(f)$. Since $[0]$ is clopen, $\occ_n(x,0)/n\to t':=\nu([0])$. Apply (a) with $k+1$ in place of $k$, $h=0$ and $n=P_k$: with $\tilde r_k=\frac1{P_k}\sum_{l\le k}r_l\ell_l$ we get $|\occ_{P_k}(x,0)/P_k-\tilde r_k|\le8/k$, hence $\tilde r_k\to t'$. Since $r_k\ell_k=P_k\tilde r_k-P_{k-1}\tilde r_{k-1}$ and $\ell_k=P_k-P_{k-1}$,
\begin{gather*}
r_k-t'=\frac{P_k(\tilde r_k-t')-P_{k-1}(\tilde r_{k-1}-t')}{\ell_k},\\
\text{so}\qquad |r_k-t'|\le\tfrac43|\tilde r_k-t'|+\tfrac13|\tilde r_{k-1}-t'|\to0
\end{gather*}
by \eqref{eq:geom}. Thus $r_k\to t'$, and by the first part $x$ is generic for $\mu_{t'}$; hence $\nu=\mu_{t'}$.
\end{proof}

\subsection{Coding analytic sets}
Let $C=\{0,1\}^{\N}$ with the product topology, and for $\gamma\in C$ write $\gamma|_k=(\gamma_1,\dots,\gamma_k)$.

\begin{lemma}\label{lem:coding}
Let $A\subseteq[\frac14,\frac12]$ be analytic. There are a continuous map $t\colon C\to[\frac14,\frac12]$, a $G_\delta$ set $H\subseteq C$ with $t(H)=A$, and clopen sets $C_{n,k}\subseteq C$ $(n,k\ge1)$ such that
\begin{enumerate}[(a)]
\item $C_{n,k}$ is determined by $\gamma|_k$, and $C_{n,k}\subseteq C_{n,k+1}$;
\item $H=\bigcap_{n\ge1}\bigcup_{k\ge1}C_{n,k}$.
\end{enumerate}
\end{lemma}

\begin{proof}
If $A=\emptyset$, take $t\equiv\frac14$, $H=\emptyset$ and $C_{n,k}=\emptyset$. Otherwise, $A=h(\N^{\N})$ for a continuous $h$ \cite[Section~14]{Kec}, and $\N^{\N}$ is homeomorphic to the $G_\delta$ set $C_\infty=\{\gamma\in C:\ \gamma_l=1\text{ for infinitely many }l\}$ \cite[Section~3]{Kec}; so we may regard $h$ as a continuous map $C_\infty\to[\frac14,\frac12]$ onto $A$. Its graph $\Gamma=\{(h(\gamma),\gamma):\gamma\in C_\infty\}$ is closed in $[\frac14,\frac12]\times C_\infty$, which is a $G_\delta$ subset of $[\frac14,\frac12]\times C$; hence $\Gamma$ is a $G_\delta$ subset of $[\frac14,\frac12]\times C$, and its projection to the first coordinate is $A$. Let $e\colon C\to[\frac14,\frac12]$, $e(u)=\frac14+\frac14\sum_{l\ge1}u_l2^{-l}$, a continuous surjection, and fix a homeomorphism $C\to C\times C$, $\gamma\mapsto(u(\gamma),v(\gamma))$. Put
\[
t(\gamma)=e(u(\gamma)),\qquad H=\{\gamma\in C:\ (e(u(\gamma)),v(\gamma))\in\Gamma\}.
\]
Then $H$ is a $G_\delta$ set, being the preimage of $\Gamma$ under a continuous map, and $t(H)=\{a:\exists v\ (a,v)\in\Gamma\}=A$ because $e$ is onto. Write $H=\bigcap_nU_n$ with $U_n$ open, and let $C_{n,k}$ be the union of the cylinders $[w]$ with $|w|\le k$ and $[w]\subseteq U_n$. These sets are clopen, satisfy (a), and $\bigcup_kC_{n,k}=U_n$.
\end{proof}

\subsection{The construction}

\begin{proposition}\label{prop:construction}
Let $t$, $H$ and $(C_{n,k})$ be as in Lemma~\ref{lem:coding}. There is a subshift $(X,\sigma)$ with $\M(\sigma|_X)=\{\mu_s:s\in[0,1]\}$ and
\[
\Mgen(\sigma|_X)=\{\delta_p,\delta_q\}\cup\{\mu_s:\ s\in t(H)\}.
\]
\end{proposition}

\begin{proof}
For $\gamma\in C$ and $k\ge1$ let
\[
m_k(\gamma)=\max\{n\le k:\ \gamma\in C_{j,k}\text{ for all }j\le n\}\in\{0,\dots,k\}
\]
(with $m_k(\gamma)=0$ if the set of such $n\ge1$ is empty). By (a), $m_k(\gamma)$ depends only on $\gamma|_k$ and is non-decreasing in $k$. We claim that
\begin{equation}\label{eq:mk}
m_k(\gamma)\to\infty\iff\gamma\in H,\qquad\text{and otherwise } m_k(\gamma)\text{ is eventually constant.}
\end{equation}
Indeed, if $\gamma\in H$, then for each $n$ and each $j\le n$ there is $k_j$ with $\gamma\in C_{j,k}$ for $k\ge k_j$; so $m_k(\gamma)\ge n$ for $k\ge\max\{n,k_1,\dots,k_n\}$. 

Conversely, if $m_k(\gamma)\ge n$ for some $k$, then $\gamma\in C_{n,k}\subseteq\bigcup_{k'}C_{n,k'}$; so $m_k(\gamma)\to\infty$ implies $\gamma\in\bigcap_n\bigcup_{k'}C_{n,k'}=H$, by Lemma~\ref{lem:coding}(b).

Define
\[
r_k(\gamma)=t\big(\gamma|_k0^\infty\big)+(-1)^k\,\frac{2^{-m_k(\gamma)}}8\in\Big[\frac18,\frac58\Big],\qquad x^{(\gamma)}=x[r(\gamma)],
\]
where $\gamma|_k0^\infty$ denotes the sequence $\gamma_1\dots\gamma_k000\dots$. The segment $S_k$ of $x^{(\gamma)}$ depends only on $\gamma|_k$, and the segment lengths do not depend on $\gamma$; hence $x^{(\gamma)}$ and $x^{(\gamma')}$ agree on $[0,P_k)$ whenever $\gamma|_k=\gamma'|_k$, and $\gamma\mapsto x^{(\gamma)}$ is continuous. Let
\[
X=Z\cup\{\sigma^m(x^{(\gamma)}):\ \gamma\in C,\ m\ge0\}.
\]

\smallskip
\noindent\emph{$X$ is a subshift.} Clearly $\sigma(X)\subseteq X$. Let $z=\lim_i\sigma^{m_i}(x^{(\gamma^{(i)})})$. Passing to a subsequence, $\gamma^{(i)}\to\gamma\in C$ and either $m_i=m$ for all $i$, or $m_i\to\infty$. In the first case $z=\sigma^m(x^{(\gamma)})$ by continuity. In the second case, let $k_i\to\infty$ be such that $m_i\ge P_{k_i-1}$; by Lemma~\ref{lem:stage}(b), $\sigma^{m_i}(x^{(\gamma^{(i)})})$ is $\lfloor k_i/8\rfloor$-sparse, and Lemma~\ref{lem:Z}(b) gives $z\in Z$. Together with the closedness of $Z$, this shows that $X$ is closed.

\smallskip
\noindent\emph{Invariant measures.} By Lemma~\ref{lem:stage}(b), $\sigma^m(x^{(\gamma)})\notin Z$, and taking $\gamma^{(i)}=\gamma$ in the previous argument shows that $\omega(\sigma^m(x^{(\gamma)}))\subseteq Z$. Since $p,q\in Z\subseteq X$, Lemma~\ref{lem:Z}(c) gives $\M(\sigma|_X)=\{\mu_s:s\in[0,1]\}$.

\smallskip
\noindent\emph{Generic points.} By Lemma~\ref{lem:stage}(c), $\sigma^m(x^{(\gamma)})$ is generic for some measure if and only if $(r_k(\gamma))_k$ converges. Let $t_k=t(\gamma|_k0^\infty)\to t(\gamma)$. If $\gamma\in H$, then $m_k(\gamma)\to\infty$ by \eqref{eq:mk}, so $r_k(\gamma)\to t(\gamma)$, and $\sigma^m(x^{(\gamma)})$ is generic for $\mu_{t(\gamma)}$. If $\gamma\notin H$, then $m_k(\gamma)=m_\infty$ for large $k$, so $r_k(\gamma)=t_k+(-1)^k\theta$ with $\theta=2^{-m_\infty}/8>0$; then $|r_{k+1}-r_k|\to2\theta>0$, and $\sigma^m(x^{(\gamma)})$ is not generic for any measure. Since the points of $Z$ are generic for $\delta_p$ or $\delta_q$ (Lemma~\ref{lem:Z}(a)), we obtain
\[
\Mgen(\sigma|_X)=\{\delta_p,\delta_q\}\cup\{\mu_{t(\gamma)}:\ \gamma\in H\}=\{\delta_p,\delta_q\}\cup\{\mu_s:\ s\in t(H)\}.\qedhere
\]
\end{proof}

\begin{proof}[Proof of Theorem~\ref{thm:E}]
Apply Proposition~\ref{prop:construction} to the data of Lemma~\ref{lem:coding}; since $t(H)=A$, this gives $\M(\sigma|_X)=\{\mu_s\}$ and $\Mgen(\sigma|_X)=\{\delta_p,\delta_q\}\cup\{\mu_s:s\in A\}$. 
The map $\Phi\colon[0,1]\to\M(\sigma|_X)$, $\Phi(s)=\mu_s$, is a homeomorphism, and $\Phi^{-1}(\Mgen(\sigma|_X))=\{0,1\}\cup A$. As $A\subseteq[\frac14,\frac12]$, we have $A=\Phi^{-1}(\Mgen(\sigma|_X))\cap[\frac14,\frac12]$; hence $\Mgen(\sigma|_X)$ is Borel if and only if $A$ is Borel, and it has the same Borel rank as $A$ (for ranks $\ge2$). There are analytic non-Borel subsets of $[\frac14,\frac12]$ \cite[Section~14]{Kec}, and Borel subsets of arbitrarily large rank \cite[Section~22]{Kec}.
\end{proof}

\begin{corollary}\label{cor:Gdelta}
There is a subshift $(X,\sigma)$ for which $\Mgen(\sigma)$ is a $G_\delta$ set that is not an $F_\sigma$ set. Consequently, $(X,\sigma)$ does not have eventually bounded generic rates.
\end{corollary}

\begin{proof}
Let $t(\gamma)=\frac14+\frac12\sum_{l\ge1}\gamma_l3^{-l}$, which is a homeomorphism of $C$ onto a Cantor set $K\subseteq[\frac14,\frac12]$, and let $H=C_\infty$ be the set of sequences with infinitely many ones. Put $C_{n,k}=\{\gamma:\ \#\{l\le k:\gamma_l=1\}\ge n\}$; these clopen sets satisfy (a) and (b) of Lemma~\ref{lem:coding}. Proposition~\ref{prop:construction} gives a subshift with $\Phi^{-1}(\Mgen)=\{0,1\}\cup A$, where $A=t(C_\infty)=K\setminus t(D)$ and $D=C\setminus C_\infty$ is countable and dense. Thus $A$ is a $G_\delta$ set, and so is $\{0,1\}\cup A$. If $A$ were $F_\sigma$, say $A=\bigcup_iF_i$ with $F_i$ closed, then each $t^{-1}(F_i)\subseteq C_\infty$ would be a closed set missing the dense set $D$, hence nowhere dense, and $C=C_\infty\cup D$ would be meager, contradicting Baire's theorem. Hence $A$, and therefore $\{0,1\}\cup A$, is not $F_\sigma$. The last assertion follows from Theorem~\ref{thm:B}.
\end{proof}

\begin{remark}
For this choice, $m_k(\gamma)=\#\{l\le k:\gamma_l=1\}$, and the construction above is the following explicit example: $r_k(\gamma)=\frac14+\frac12\sum_{l\le k}\gamma_l3^{-l}+(-1)^k\,2^{-\#\{l\le k:\gamma_l=1\}}/8$, and $x^{(\gamma)}$ is generic exactly when $\gamma$ has infinitely many ones. Theorem~\ref{thm:E} shows that this is just the simplest instance of a much more general phenomenon.
\end{remark}

\section{Examples}\label{sec:examples}

This section illustrates the possible behaviors of $\Mgen(f)$. Besides Theorem~\ref{thm:E} and Corollary~\ref{cor:Gdelta}, we obtain: $\Mgen(f)$ closed (Examples~\ref{ex:classical}--\ref{ex:disc} and~\ref{ex:closure}); non-closed but both $G_\delta$ and $F_\sigma$ (Example~\ref{ex:circles}); countable and dense in $\M(f)$ but different from $\M(f)$ (Example~\ref{ex:T}).

\begin{example}\label{ex:classical}
Several classical systems are pointwise generic, and for them $\Mgen(f)$ has a simple description.
\begin{enumerate}[(1)]
\item If $(X,f)$ is uniquely ergodic with invariant measure $\mu$, then $\Mgen(f)=\Merg(f)=\{\mu\}$ (Theorem~\ref{thm:Oxtoby}).
\item If $f=\mathrm{id}_X$, then $\Mgen(f)=\Merg(f)=\{\delta_x:x\in X\}$, which is homeomorphic to $X$, hence compact.
\item If $f$ is a homeomorphism of the circle, every point is generic for an ergodic measure, and $\Mgen(f)=\Merg(f)$ is compact. Indeed, if $f$ preserves orientation and has rational rotation number $p/q$ in lowest terms, every orbit is asymptotic to a periodic orbit of period $q$ (see \cite[Chapter~11]{KH}), so it is generic for a periodic measure by Proposition~\ref{prop:finite-omega}, and $\Merg(f)=\{\frac1q\sum_{j<q}\delta_{f^jx}:\ x\in\mathrm{Fix}(f^q)\}$ is a continuous image of the compact set $\mathrm{Fix}(f^q)$. If the rotation number is irrational, $f$ is uniquely ergodic. If $f$ reverses orientation, then $f^2$ preserves orientation and has fixed points, so every orbit of $f$ is asymptotic to a periodic orbit of period $1$ or $2$, and $\Merg(f)=\{\frac12(\delta_x+\delta_{fx}):\ x\in\mathrm{Fix}(f^2)\}$ is compact.
\item More generally, suppose that the empirical measures converge uniformly: there is $A\colon X\to\M(X)$ with $\sup_{x}d(A_n(x),A(x))\to0$. Then $A$ is continuous, every point is generic, and $\Mgen(f)=A(X)$ is compact. Moreover every generated measure is ergodic. Indeed, let $\mu=A(x)$ and $y=\lim_if^{m_i}(x)\in\omega(x)$; since $A\circ f=A$ and $A$ is continuous, $A(y)=\lim_iA(f^{m_i}x)=\mu$. Hence $\omega(x)\subseteq G_\mu(f)$, and by Lemma~\ref{lem:omega}(b), $\mu(G_\mu(f))\ge\mu(\omega(x))\ge\mu(\supp\mu)=1$, so $\mu$ is ergodic. Systems with uniform convergence of empirical measures are the weakly mean equicontinuous systems \cite{ZZ20,DW20}; see also \cite{CKLP22}.\hfill$\square$
\end{enumerate}
\end{example}

\begin{example}\label{ex:AASP}
If $(X,f)$ has the asymptotic average shadowing property, then every invariant measure admits generic points \cite{DTY15,KLO17}, so $\Mgen(f)=\M(f)$ is compact. The property holds for systems with the specification property \cite{DTY15} and, for surjective systems, with the almost specification property \cite{KKO14}.\hfill$\square$
\end{example}

In Examples~\ref{ex:disc}--\ref{ex:closure} we identify $\R^2$ with $\mathbb C$, and denote by $\mathbb S^1$ the unit circle and by $\lambda$ its normalized Lebesgue measure.

\begin{example}\label{ex:disc}
Let $\mathbb D\subseteq\mathbb C$ be the closed unit disc, $z_j=\big(1+\frac1{j+1}\big)e^{2\pi i\sqrt j}$ for $j\ge0$, $X=\mathbb D\cup\{z_j:j\ge0\}$, $f=\mathrm{id}$ on $\mathbb D$ and $f(z_j)=z_{j+1}$. Since $|z_{j+1}-z_j|\to0$ and $\mathrm{dist}(z_j,\mathbb S^1)\to0$, $X$ is compact and $f$ is continuous. If $\mu\in\M(f)$, then $\mu(\{z_0\})=\mu(f^{-1}\{z_0\})=0$ and, inductively, $\mu(\{z_{j+1}\})=\mu(f^{-1}\{z_{j+1}\})=\mu(\{z_j\})=0$; hence $\M(f)$ is the set of all Borel probability measures on $\mathbb D$, and $\Merg(f)=\{\delta_x:x\in\mathbb D\}$. By Fejér's theorem \cite[Chapter~1, \S2]{KN74} the numbers $\sqrt j\bmod1$ are equidistributed, so every $z_j$ is generic for $\lambda$, which is not ergodic for $f$. Thus $\Mgen(f)=\Merg(f)\cup\{\lambda\}$ is compact, and $f$ is pointwise generic but not pointwise ergodic.\hfill$\square$
\end{example}

\begin{example}\label{ex:circles}
Let $(b_j)_{j\ge1}$ be a decreasing sequence of irrational numbers in $(0,1)$ converging to $b_0=0$, let $X=\bigcup_{j\ge0}\mathbb S^1\times\{b_j\}$ with $\mathbb S^1=\R/\Z$, and $f(x,b_j)=(x+b_j,b_j)$. Thus $f$ is an irrational rotation on $\mathbb S^1\times\{b_j\}$ for $j\ge1$ and the identity on $\mathbb S^1\times\{0\}$; it is continuous because $b_j\to0$. Let $\lambda_j$ be the Lebesgue measure on $\mathbb S^1\times\{b_j\}$. Every point is generic for an ergodic measure, so
\[
\Mgen(f)=\Merg(f)=\{\delta_{(x,0)}:\ x\in\mathbb S^1\}\cup\{\lambda_j:\ j\ge1\}.
\]
This set is $G_\delta$ and also $F_\sigma$, being the union of a compact set and a countable set. It is not closed: $\lambda_j\to\lambda_0$, which is not ergodic and not generated, since every point of $\mathbb S^1\times\{0\}$ is generic for its Dirac measure.\hfill$\square$
\end{example}

\begin{example}\label{ex:reverse}
Let $X_0=\mathbb S^1\cup\{0\}\subseteq\mathbb C$, $y_j=2^{-j}$ and $x_j=\big(1+\frac1j\big)e^{2\pi i\sqrt j}$ for $j\ge1$, and $X=X_0\cup\{x_j,y_j:j\ge1\}$. Define $f=\mathrm{id}$ on $X_0$, $f(y_{j+1})=y_j$, $f(y_1)=x_1$ and $f(x_j)=x_{j+1}$. As in Example~\ref{ex:disc}, $X$ is compact and $f$ is a homeomorphism. The points $x_j,y_j$ lie on a single orbit, which accumulates on $0$ in the past and on $\mathbb S^1$ in the future. Every invariant measure of $f$ or $f^{-1}$ gives mass zero to this orbit, so $\M(f)=\M(f^{-1})$ is the set of probability measures on $X_0$ and $\Merg(f)=\Merg(f^{-1})=\{\delta_x:x\in X_0\}$. The points $x_j,y_j$ are generic for $\lambda$ under $f$ and for $\delta_0$ under $f^{-1}$, so
\[
\Mgen(f)=\Merg(f)\cup\{\lambda\}\ne\Merg(f^{-1})=\Mgen(f^{-1}).
\]
Thus, although $\M(f)=\M(f^{-1})$, a measure generated for $f$ need not be generated for $f^{-1}$.\hfill$\square$
\end{example}

\begin{example}\label{ex:closure}
Let $X$ and $f$ be as in Example~\ref{ex:reverse}, regarded as a subset of $\mathbb C\times\{0\}\subseteq\mathbb C\times\R$. Let $Y=\bigcup_{j\ge1}\mathbb S^1\times\{1/j\}$ and $\hat X=X\cup Y$. Let $(\alpha_j)$ be a decreasing sequence of irrational numbers converging to $0$, and define $\hat f=f$ on $X$ and $\hat f=R_{\alpha_j}$, the rotation by $\alpha_j$, on $\mathbb S^1\times\{1/j\}$. Then $\hat X$ is compact and $\hat f$ is a homeomorphism. Let $\lambda_j$ be the Lebesgue measure on $\mathbb S^1\times\{1/j\}$. Then
\[
\Merg(\hat f)=\{\delta_x:\ x\in X_0\}\cup\{\lambda_j:\ j\ge1\},\qquad \Mgen(\hat f)=\Merg(\hat f)\cup\{\lambda\}.
\]
Since $\lambda_j\to\lambda$, we have $\Mgen(\hat f)=\cl{\Merg(\hat f)}$, which is compact, while $\Merg(\hat f)$ is a $G_\delta$ set that is not closed. Thus $\Mgen$ may have strictly lower descriptive complexity than $\Merg$.\hfill$\square$
\end{example}

\medskip
\noindent\textbf{Symbolic examples.} The remaining examples are subshifts of $\Sigma_2$; they are inspired by Bowen's eye \cite{GKK07}, see also the map $f^2$ in the example of \cite[p.~2744]{ZZ20}. We use the notation of Sections~\ref{sec:prelim} and~\ref{sec:generic}. Note that $(\Sigma_2,\sigma)$ has the specification property, so $\Mgen(\sigma)=\M(\sigma)$; the examples below are subshifts with non-generated measures.

\begin{example}\label{ex:Z}
Let $X=Z$ and $f=\sigma|_Z$. By Lemma~\ref{lem:Z}, $\M(f)=\{\mu_s:s\in[0,1]\}$, and
\[
G_{\delta_p}(f)=\{p\}\cup\{1^a0^\infty:a\ge1\},\qquad G_{\delta_q}(f)=\{q\}\cup\{0^a1^\infty:a\ge1\},
\]
so $f$ is pointwise ergodic, $\Mgen(f)=\Mdis(f)=\Merg(f)=\{\delta_p,\delta_q\}$, and $G_{\mu_s}(f)=\emptyset$ for $0<s<1$. Here $A(0^a1^\infty)=\delta_q$ for all $a\ge1$ while $0^a1^\infty\to p$ and $A(p)=\delta_p$, so $A$ is discontinuous at $p$.\hfill$\square$
\end{example}

\begin{example}\label{ex:T}
Let $T=\{t_1,t_2,\dots\}\subseteq(0,1)$ be a nonempty countable set, finite or infinite. For each $j$ write $t=t_j$, let $c=c_j=\big\lceil(j+1)/\min\{t,1-t\}\big\rceil$ and
\begin{gather*}
\ell_k=k+c,\qquad a_k=\lceil t\ell_k\rceil,\qquad b_k=\ell_k-a_k=\lfloor(1-t)\ell_k\rfloor,\\
x^{(j)}=0^{a_1}1^{b_1}0^{a_2}1^{b_2}\cdots .
\end{gather*}
Then $a_k\ge tc\ge j+1$ and $b_k\ge\lfloor(1-t)c\rfloor\ge j+1$, so every run of $x^{(j)}$ has length at least $j+1$, and the pair $(a_k,b_k)$ determines $k$. Let
\[
X_T=\cl{\textstyle\bigcup_j\{\sigma^m(x^{(j)}):m\ge0\}},\qquad f=\sigma|_{X_T}.
\]
We show that $\M(f)=\{\mu_s:s\in[0,1]\}$ and $\Mgen(f)=\{\delta_p,\delta_q\}\cup\{\mu_t:t\in T\}$.

\smallskip
\noindent\emph{Step 1: every $\sigma^m(x^{(j)})$ is generic for $\mu_{t_j}$.} Fix $j$ and write $x=x^{(j)}$, $t=t_j$, $c=c_j$. The first $k$ pairs have total length $P_k=kc+\frac{k(k+1)}2\ge\frac{k^2}2$, and their number of zeros $S_k=a_1+\dots+a_k$ satisfies $tP_k\le S_k<tP_k+k$. Let $P_k\le n<P_{k+1}$, so that $k\le\sqrt{2n}$. Each pair contains exactly one occurrence of $01$, so $\occ_n(x,01)\le k+1\le\sqrt{2n}+1$. Moreover $S_k\le\occ_n(x,0)\le S_k+a_{k+1}$ and $0\le n-P_k<\ell_{k+1}$, so
\[
|\occ_n(x,0)-tn|\le|S_k-tP_k|+t(n-P_k)+a_{k+1}\le k+2\ell_{k+1}\le3\sqrt{2n}+2c+2 .
\]
By Proposition~\ref{prop:criterion}, every $\sigma^m(x)$ is generic for $\mu_t$.

\smallskip
\noindent\emph{Step 2: the other points.} Let $z\in X_T$ not lie in the orbit of any $x^{(j)}$. Then $z=\lim_i\sigma^{m_i}(x^{(j_i)})$ and, passing to a subsequence, either $j_i\to\infty$, or $j_i=j$ for all $i$ and $m_i\to\infty$. In the first case $\sigma^{m_i}(x^{(j_i)})$ is $(j_i+1)$-sparse; in the second, the runs of $x^{(j)}$ after position $m_i$ have length at least $\min\{t,1-t\}\,k_i\to\infty$, where $k_i$ is the index of the pair containing $m_i$. In both cases $z\in Z$ by Lemma~\ref{lem:Z}(b). Also $p,q\in X_T$, since each $x^{(j)}$ has arbitrarily long runs of both symbols.

\smallskip
\noindent\emph{Conclusion.} The points $\sigma^m(x^{(j)})$ are not in $Z$ and $\omega$-limit sets lie in $Z$, so Lemma~\ref{lem:Z}(c) gives $\M(f)=\{\mu_s:s\in[0,1]\}$. Every point of $X_T$ is generic for exactly one measure in $\{\delta_p,\delta_q\}\cup\{\mu_t:t\in T\}$, and each of them occurs. Hence $f$ is pointwise generic and $\Mgen(f)=\{\delta_p,\delta_q\}\cup\{\mu_t:t\in T\}$.

Special cases: if $T=\{t\}$, then $\Mgen(f)=\{\delta_p,\delta_q,\mu_t\}$; if $T$ is finite, then $\Mgen(f)$ is finite, with exactly two ergodic measures and $|T|$ non-ergodic generated measures. 

If $T=\Q\cap(0,1)$, then $\Mgen(f)$ is countable and dense in $\M(f)$, but $\mu_s\notin\Mgen(f)$ for every irrational $s$. Under the homeomorphism $s\mapsto\mu_s$ of $[0,1]$ onto $\M(f)$, the set $\Mgen(f)$ corresponds to $\Q\cap[0,1]$, which is $F_\sigma$ but not $G_\delta$ by Baire's theorem.

Thus the density of $\Mgen(f)$ in $\M(f)$ does not imply that every invariant measure admits generic points (the set $\Merg(f)=\{\delta_p,\delta_q\}$ is not dense here, so this says nothing about Question~\ref{q:GK}).\hfill$\square$
\end{example}

\section{Final comments}
For $\Mgen(f)$, Theorem~\ref{thm:E} settles the question of Borel complexity. Two related questions remain open.

\smallskip
\noindent\emph{Borel complexity.} Theorem~\ref{thm:E} shows that, up to a homeomorphism and two extra points, every analytic subset of an interval occurs as $\Mgen(f)$; in particular $\Mgen(f)$ need not be Borel. Theorem~\ref{thm:B} shows that $\Mgen(f)$ is $F_\sigma$ when $f$ has eventually bounded generic rates. Whether $\Mdis(f)$ is always Borel (Question~\ref{q:dis}) remains open, and we have no definite expectation as to its answer.

\smallskip
\noindent\emph{The Gelfert--Kwietniak question.} Question~\ref{q:GK} remains open, and again we have no definite expectation. Theorem~\ref{thm:C} gives a positive answer at the level of strongly generated measures (Corollary~\ref{cor:C2}), but ergodic measures need not be strongly generated (Remark~\ref{rem:SG}). Example~\ref{ex:T} shows that the statement becomes false if ergodic measures are replaced by generated measures: $\Mgen(f)$ may be countable and dense in $\M(f)$ without being equal to $\M(f)$.

\smallskip
\noindent\emph{Lifting.} For a factor map, ergodic measures always have generated liftings (Proposition~\ref{prop:ergodic-lift}), whereas for non-ergodic measures this fails in general (Proposition~\ref{prop:nonlift}).


\section*{Table of notation}
\begin{center}
\small
\begin{tabular}{@{}lll@{}}
\toprule
Symbol & Meaning & Where\\
\midrule
$A_n(x)$ & empirical measure $\frac1n\sum_{j<n}\delta_{f^jx}$ & Section~\ref{sec:prelim}\\
$\M(X)$, $\M(f)$ & probability measures; $f$-invariant ones & Section~\ref{sec:prelim}\\
$\Merg(f)$ & ergodic measures & Section~\ref{sec:prelim}\\
$d$ & metric on $\M(X)$ for the weak$^*$ topology & Section~\ref{sec:prelim}\\
$G_\mu(f)$ & generic points of $\mu$ & Section~\ref{sec:generic}\\
$Q(f)$ & points generic for some invariant measure & Section~\ref{sec:generic}\\
$\Mgen(f)$ & generated measures (with a generic point) & Introduction\\
$\Mdis(f)$ & distribution measures (limits of $A_{n_k}(x)$) & Introduction\\
$\SG(f)$ & strongly generated measures & Definition~\ref{def:SG}\\
$\mu_s$ & $s\delta_p+(1-s)\delta_q$ & Section~\ref{sec:prelim}\\
$\occ_n(x,w)$ & number of occurrences of $w$ in $x_0\dots x_{n-1}$ & Section~\ref{sec:prelim}\\
$\varpi$ & modulus of continuity of the metric $d$ & Section~\ref{sec:C}\\
\bottomrule
\end{tabular}
\end{center}


\end{document}